\documentclass[pdflatex,sn-mathphys-num]{sn-jnl}% Math and Physical Sciences Numbered Reference Style
\usepackage{graphicx}%
\usepackage{multirow}%
\usepackage{amsmath,amssymb,amsfonts}%
\usepackage{amsthm}%
\usepackage{mathrsfs}%
\usepackage[title]{appendix}%
\usepackage{xcolor}%
\usepackage{textcomp}%
\usepackage{manyfoot}%
\usepackage{booktabs}%
\usepackage{algorithm}%
\usepackage{algorithmicx}%
\usepackage{algpseudocode}%
\usepackage{listings}%
\usepackage{epstopdf}

\usepackage{setspace}

\usepackage{setspace}
\usepackage{graphicx}

\usepackage{mathrsfs}

 \usepackage{color,xcolor}
\usepackage{tikz}
\usepackage{float}
\usepackage{amscd}
\usepackage{amsfonts}
\usepackage{latexsym}
\usepackage{amssymb}
\usepackage{epsf}
\usepackage{indentfirst}
\usepackage{mathrsfs}
\usepackage{graphicx}
\usepackage{amsmath}
\usepackage{epstopdf} % needed if you have eps figures in a pdflatex manuscript
\usepackage{mathptmx}      % use Times fonts if available on your TeX system

\usepackage{chngcntr}

\usepackage{caption}

\theoremstyle{thmstyleone}%
\newtheorem{theorem}{Theorem}%  meant for continuous numbers
\theoremstyle{thmstyletwo}%
\newtheorem{example}{Example}%
\newtheorem{remark}{Remark}%

\theoremstyle{thmstylethree}%
\newtheorem{definition}{Definition}%

\newtheorem{lemma}[theorem]{Lemma}

\begin{document}

\title[A class of robust and efficient relaxation Runge-Kutta methods using a novel relaxation technique]{A class of robust and efficient relaxation Runge-Kutta methods using a novel relaxation technique}

%%=============================================================%%
%% GivenName	-> \fnm{Joergen W.}
%% Particle	-> \spfx{van der} -> surname prefix
%% FamilyName	-> \sur{Ploeg}
%% Suffix	-> \sfx{IV}
%% \author*[1,2]{\fnm{Joergen W.} \spfx{van der} \sur{Ploeg} 
%%  \sfx{IV}}\email{iauthor@gmail.com}
%%=============================================================%%

\author*[1]{ \sur{Xiao Tang}}\email{tangx@xtu.edu.cn}

%\author[2,3]{\fnm{Second} \sur{Author}}\email{iiauthor@gmail.com}
%\equalcont{These authors contributed equally to this work.}

%\author[1,2]{\fnm{Third} \sur{Author}}\email{iiiauthor@gmail.com}
%\equalcont{These authors contributed equally to this work.}

\affil*[1]{\orgdiv{School of Mathematics and Computational Science \& Hunan Key Laboratory for Computation and Simulation in Science and Engineering}, \orgname{Xiangtan University}, \orgaddress{\street{Yuhu District}, \city{Xiangtan}, \postcode{411105}, \state{Hunan}, \country{China}}}

%\affil[2]{\orgdiv{Department}, \orgname{Organization}, \orgaddress{\street{Street}, \city{City}, \postcode{10587}, \state{State}, \country{Country}}}

%\affil[3]{\orgdiv{Department}, \orgname{Organization}, \orgaddress{\street{Street}, \city{City}, \postcode{610101}, \state{State}, \country{Country}}}

%%==================================%%
%% Sample for unstructured abstract %%
%%==================================%%

\abstract{In this paper, we provide a novel relaxation factor selection technique for the relaxation Runge-Kutta (RRK) methods designed to preserve conservation or dissipativity.
In the conservative case, our relaxation technique is equivalent to the commonly used relaxation technique introduced by [D. I. Ketcheson, SIAM J. Numer. Anal., 57 (2019), pp. 2850--2870],
while in the dissipative case, our relaxation technique differs from the commonly used one
and can endow the corresponding RRK methods with advantages in terms of robustness, computational accuracy and computational cost.
Under strict dissipation condition and appropriate assumptions,
we show that the use of our new relaxation technique enables the corresponding RRK methods to preserve the convergence order of the original Runge-Kutta methods
in both the incremental direction technique (step-size does not change with the relaxation factor) and the relaxation technique (step-size changes with the relaxation factor) cases.
Finally, through several numerical examples, we provide a detailed comparison of the numerical performance of the two types of relaxation techniques.}


%%\pacs[JEL Classification]{D8, H51}


\maketitle

\section{Introduction}
\label{sec1}

Consider the following ordinary differential equations (ODEs)
\begin{flalign}
\left\{
\begin{aligned}
    &y'(t) = f(t,y(t)), \quad t \in (t_0, T],\\
    &y(t_0) = y_0,
\end{aligned}
\right.
\label{eq:1.1}
\end{flalign}
where $y:\mathbb{R}\longrightarrow \mathbb{R}^d$ and $f: \mathbb{R}\times \mathbb{R}^d\longrightarrow \mathbb{R}^d$. Let $\eta: \mathbb{R}^d\longrightarrow \mathbb{R}$ denote a smooth convex function.
The problem \eqref{eq:1.1} is said to be dissipative with respect to function $\eta$ when
\begin{flalign}
	\frac{d}{dt}\eta(y(t))=\langle\eta'(y(t)), ~f(t,y(t))\rangle \leq 0,~~~~y(t)\in\mathbb{R}^d,\label{eq:1.2}
\end{flalign}
here and throughout, $\langle\cdot,\cdot\rangle$ denotes an inner product.
In particular, if
\begin{flalign}
	\frac{d}{dt}\eta(y(t))=\langle\eta'(y(t)), ~f(t,y(t))\rangle=0,~~~~y(t)\in\mathbb{R}^d,\label{eq:1.2x}
\end{flalign}
then the problem \eqref{eq:1.1} is said to be conservative.

If the problem \eqref{eq:1.1} is dissipative or conservative with respect to $\eta$, we have,
\begin{flalign}
	\eta(y(t_{n+1}))\leq \eta(y(t_n)),~~t_{n+1}\geq t_{n}  \label{eq:1.3}
\end{flalign}
or
\begin{flalign}
	\eta(y(t_{n+1}))= \eta(y(t_n)),~~t_{n+1}\geq t_{n},  \label{eq:1.3x}
\end{flalign}
respectively.
When designing numerical methods for solving such problems, it is natural to expect that the obtained numerical solutions $y_{n+1}, y_n$ also satisfy
\begin{flalign}
	\eta(y_{n+1})\leq \eta(y_n)   \label{eq:1.4}
\end{flalign}
or
\begin{flalign}
	\eta(y_{n+1})= \eta(y_n).   \label{eq:1.4x}
\end{flalign}
Herein, a numerical method is called dissipativity preserving (or monotonicity preserving) if it guarantees \eqref{eq:1.4},
and when it guarantees \eqref{eq:1.4x}, the method is called conservative.

In many applications, numerical conservation or dissipativity preservation is very important.
If these properties are violated, the resulting numerical solution may be physically unreasonable and qualitatively incorrect.
Nevertheless, many commonly used numerical methods cannot maintain conservation or dissipativity, such as the classical explicit Runge-Kutta (RK) methods (see, e.g., \cite{MR3953465, MR3690156,MR2249160}).
Algebraically stable implicit RK methods (see, e.g., \cite{MR2657217, MR2221614}) can preserve these properties unconditionally, but they require solving a linear or even nonlinear system of equations at each step, and the computational cost is usually very high when solving high-dimensional or complex problems.

While classical explicit RK methods cannot preserve conservation or dissipativity,
some explicit conservative or dissipativity-preserving methods have been developed by going outside these traditional classes (see, e.g., \cite{MR774402, del2002explicit,calvo2006preservation,calvo2010projection}).
In particular, the references \cite{ketcheson2019relaxation, ranocha2020relaxationH, ranocha2020relaxation} provided a family of relaxation RK (RRK) methods that are conservative or dissipativity-preserving.
These methods have attracted much attention from many scholars and inspired many further research work.
In \cite{ranocha2020general}, the relaxation idea is applied to multistep methods. In \cite{li2023implicit,li2023relaxation,MR4536171,zhang2026class},
the authors constructed relaxation implicit-explicit methods and relaxation exponential methods.
To preserve multiple conserved quantities, the authors of \cite{li2025stabilized,li2024multiple,MR4627379,MR4839169} constructed multiple-relaxation methods.
In addition, the authors of \cite{MR4997797,MR4432266} combined relaxation technique with adaptive variable step-size methods.

Although the relaxation technique introduced in \cite{ketcheson2019relaxation, ranocha2020relaxation} has been successfully applied to many problems,
there is still a need for further improvement and optimization in solving dissipation problems using this type of relaxation technique.
In the dissipative case, the relaxation factor of the RRK methods proposed in \cite{ketcheson2019relaxation, ranocha2020relaxation} may be less than 0 for even moderately small step-sizes, which can cause the RRK methods to become unstable.
In fact, from the numerical results in Section \ref{sec.4}, it can be found that even in the case where the original RK method is stable and feasible,
the RRK method proposed in \cite{ketcheson2019relaxation, ranocha2020relaxation} may still be unstable due to the relaxation factor less than 0.
In addition, due to the introduction of the relaxation factor (or perturbation), the convergence accuracy of the RRK methods is often lower than that of the original RK methods.
In particular, in the case of incremental direction technique (IDT), the corresponding RRK methods may suffer from order reduction (see \cite{ketcheson2019relaxation, ranocha2020relaxation} and Section \ref{sec.4}).

In the present paper, we propose an innovative technique for selecting the relaxation factor. In the conservative case, our relaxation technique is equivalent to the relaxation technique introduced in \cite{ketcheson2019relaxation, ranocha2020relaxation}, while in the dissipative case, compared with the relaxation technique in \cite{ketcheson2019relaxation, ranocha2020relaxation},
our new relaxation technique has the following features:

$\bullet$ \hangindent=2em \hangafter=1 our relaxation technique can typically enable the corresponding RRK methods to exhibit better
                                       robustness (with a larger stable and applicable step-size range);
                                       meanwhile, if the original RK method is stable and feasible, then our corresponding RRK method is also guaranteed to be stable and feasible;

$\bullet$ \hangindent=2em \hangafter=1 the relaxation factor selected by our relaxation technique typically deviates from 1 by a smaller margin, thereby endowing the corresponding RRK methods with better computational accuracy;
                                       in particular, under strict dissipativity condition,
                                       our relaxation technique can enable the corresponding RRK methods to preserve the convergence order of the original RK methods in both the IDT and the relaxation
                                       technique (RT) cases;

$\bullet$ \hangindent=2em \hangafter=1 our relaxation technique usually requires less computational cost to compute the relaxation factor; specifically,
                                       when $\eta(y)$ is an inner-product norm, our relaxation technique
                                       requires only two inner-product computations per step, independent of the number of stages or the order of the methods; and when $\eta(y)$ is a general convex function,
                                       our relaxation technique usually dose not need to solve a scalar equation at every step, but only at a small number of steps.

The rest of this paper is organized as follows. The next section reviews the RRK methods introduced in \cite{ketcheson2019relaxation, ranocha2020relaxation}.
In Section \ref{sec.3}, we introduce our new relaxation technique and analyze the convergence of the corresponding RRK methods.
Finally, the detailed numerical comparison results of two types of relaxation techniques are presented in Section \ref{sec.4}.

\section{A review of the existing RRK methods}
\label{sec.2}

For the convenience of subsequent description and comparison, we first briefly review the existing RRK methods introduced in \cite{ketcheson2019relaxation, ranocha2020relaxation}.
Since this paper mainly discusses the dissipative case, we will focus on the dissipative case in the following.
According to the function $\eta(y)$, we will present our introduction in two cases: the case where $\eta(y)=\parallel y\parallel^2$ ($\parallel\cdot\parallel$ is the norm induced by the inner product $\langle\cdot,\cdot\rangle$),
and the case where $\eta(y)$ is a general smooth convex function.

\subsection{The case of $\eta(y)=\parallel y\parallel^2$}

Let us start by introducing the RK methods for solving the ODE \eqref{eq:1.1}.
Let $h=\frac{T-t_0}{N},~N\in \mathbb{Z}^+$ represent the time step-size.
Use $y_n$ to represent the numerical solution of the exact solution $y(t_n)$ with $t_n = t_0+nh$. Then, for the ODE \eqref{eq:1.1}, an $s$-stage RK method can be written as
\begin{align}
	k_i &=y_n+h\sum\limits_{j=1}^sa_{ij}f(t_n+c_jh, k_j),  \quad c_i=\sum\limits_{j=1}^s a_{ij},\quad i=1, 2,\dots, s, \label{eq:2.1}\\
	y_{n+1} &= y_n+h\sum\limits_{j=1}^sb_{j}f(t_n+c_jh, k_j). \label{eq:2.2}
\end{align}

The RRK methods proposed in \cite{ketcheson2019relaxation} are a class of modified RK methods designed to guarantee \eqref{eq:1.4} or \eqref{eq:1.4x} with $\eta(y)=\parallel y\parallel^2$.
They are obtained by replacing \eqref{eq:2.2} with
\begin{align}
	y_{n+1}^{\gamma} &= y_n+\gamma_nh\sum\limits_{j=1}^sb_{j}f(t_n+c_jh, k_j),  \label{eq:2.3}
\end{align}
where $k_j$ is defined by \eqref{eq:2.1}.
The only difference between \eqref{eq:2.2} and \eqref{eq:2.3} is that \eqref{eq:2.3} has an additional relaxation factor $\gamma_n$.

To guarantee
\begin{flalign}
	\parallel y_{n+1}^{\gamma}\parallel^2\leq \parallel y_{n}\parallel^2.   \label{eq:2.4}
\end{flalign}
In \cite{ketcheson2019relaxation}, the relaxation factor $\gamma_n$ is defined by
\begin{flalign}
\gamma_n=\left\{
\begin{aligned}
    &1, \quad &\parallel \sum\limits_{i,j=1}^sb_{j}f_j\parallel^2=0,\\
    &\frac{2\sum\limits_{i,j=1}^sb_{i}a_{ij}\langle f_i, f_j\rangle}
    {\sum\limits_{i,j=1}^sb_{i}b_{j}\langle f_i, f_j\rangle}, \quad &\parallel \sum\limits_{i,j=1}^sb_{j}f_j\parallel^2\neq 0,
\end{aligned}
\right.
\label{eq:2.5}
\end{flalign}
where $f_j=f(t_n+c_jh, k_j)$.
For the case $\parallel \sum\limits_{i,j=1}^sb_{j}f_j\parallel^2=0$, it is easy to verify that \eqref{eq:2.4} holds by combining \eqref{eq:2.3} and \eqref{eq:2.5}.
For the case $\parallel \sum\limits_{i,j=1}^sb_{j}f_j\parallel^2\neq 0$,
according to \eqref{eq:2.1} and \eqref{eq:2.3}, it is not difficult to show that
\begin{align}
	\parallel y_{n+1}^{\gamma}\parallel^2-\parallel y_{n}\parallel^2
=2\gamma_nh\sum\limits_{j=1}^sb_{j}\langle k_j, f_j\rangle
&-2\gamma_nh^2\sum\limits_{i,j=1}^sb_{i}a_{ij}\langle f_j, f_i\rangle  \nonumber\\
&+\gamma_n^2h^2\sum\limits_{i,j=1}^sb_{i}b_{j}\langle f_i, f_j\rangle.
\label{eq:2.6}
\end{align}
Combining \eqref{eq:2.5} and \eqref{eq:2.6} yields
\begin{flalign}
	\parallel y_{n+1}^{\gamma}\parallel^2-\parallel y_{n}\parallel^2
=2\gamma_nh\sum\limits_{j=1}^sb_{j}\langle k_j, f_j\rangle.  \label{eq:2.7}
\end{flalign}
Note that if $\eta(y)=\parallel y\parallel^2$, it follows from \eqref{eq:1.2} that
\begin{flalign}
	\langle k_j, f_j\rangle\leq 0,~~~~j=1,2,\dots,s.\label{eq:2.8}
\end{flalign}
Therefore, if $b_j\geq 0, j=1,2,\dots,s$ and $\gamma_n>0$, the inequality \eqref{eq:2.4} holds automatically.

It follows from the results in \cite{ketcheson2019relaxation} that, under appropriate assumptions, the relaxation factor
$\gamma_n$ defined by \eqref{eq:2.5} tends to one as $h$ tends to zero.

\begin{lemma}~(\cite{ketcheson2019relaxation})~
\label{lem1}
Let $a_{ij}, b_j$ denote the coefficients of an RK method of order $p$ and $f$ be a sufficiently smooth function, then
\begin{flalign}
	\gamma_n=1+\mathcal{O}(h^{p-1}). \label{eq:2.9}
\end{flalign}
\end{lemma}

\subsection{The case of a general smooth convex function}

In this subsection, we discuss the case where $\eta(y)$ is a general smooth convex function.
The authors of \cite{ranocha2020relaxation} extended the RRK method \eqref{eq:2.3} to this case.

When $\eta(y)$ is a general smooth convex function, the relaxation factor $\gamma_n$ in \eqref{eq:2.3} will no longer have an explicit expression of the form \eqref{eq:2.5}.
According to \cite{ranocha2020relaxation}, in this case, the relaxation factor $\gamma_n$ is determined by the scalar equation
\begin{flalign}
	\eta(y_{n+1}^{\gamma})-\eta(y_{n})
=\gamma_nh\sum\limits_{j=1}^sb_{j}\langle \eta'(k_j), f_j\rangle.  \label{eq:2.10}
\end{flalign}
Note that
\begin{flalign}
	\langle \eta'(k_j), f_j\rangle\leq 0,~~~~j=1,2,\dots,s, \label{eq:2.11}
\end{flalign}
then if $b_j\geq 0, j=1,2,\dots,s$ and $\gamma_n>0$, we have
\begin{flalign}
	\eta(y_{n+1}^{\gamma})\leq\eta(y_{n}). \label{eq:2.12}
\end{flalign}

Let
\begin{flalign}
	r(\gamma)=\eta(y_n+\gamma h\sum\limits_{j=1}^sb_{j}f_j)-\eta(y_{n})
-\gamma h\sum\limits_{j=1}^sb_{j}\langle \eta'(k_j), f_j\rangle.  \label{eq:2.13}
\end{flalign}
It follows from the results in \cite{ranocha2020relaxation} that, under appropriate assumptions,
the equation $r(\gamma)=0$ has a root that tends to one as $h$ tends to zero.

\begin{lemma}~(\cite{ranocha2020relaxation})~
\label{lem2}
Let $a_{ij}, b_j$ denote the coefficients of an RK method of order $p\geq 2$ and $f$ be a sufficiently smooth function, if $f_n^T\eta''_nf_n>0$ (Here $f_n=f(y_n)$ and $\eta''_n=\eta''(y_n).$) and $h>0$ is sufficiently small, then
the equation $r(\gamma)=0$ has a root $\gamma=1+\mathcal{O}(h^{p-1})$.
\end{lemma}

\section{New relaxation technique}
\label{sec.3}

In this section, we will introduce our new relaxation technique. Similarly, we will discuss it in two cases: the case where $\eta(y)=\parallel y\parallel^2$, and the case where $\eta(y)$ is a general smooth convex function.

\subsection{The first case}

Our RRK methods still adopts the structure of the form \eqref{eq:2.3}, i.e.,
\begin{align}
	y_{n+1}^{\gamma^{\ast}} &= y_n+\gamma_n^{\ast}h\sum\limits_{j=1}^sb_{j}f_j,  \label{eq:3.1}
\end{align}
where $k_j$ is still defined by \eqref{eq:2.1}.
For our RRK method \eqref{eq:3.1}, the way of choosing $\gamma_n^{\ast}$ will be different from
the way of choosing $\gamma_n$.

Note that
\begin{align}
	\parallel y_{n+1}^{\gamma^{\ast}}\parallel^2-\parallel y_{n}\parallel^2
=2\gamma_n^{\ast}h\langle y_n,\sum\limits_{j=1}^sb_{j}f_j\rangle
+(\gamma_n^{\ast}h)^2\parallel\sum\limits_{j=1}^sb_{j}f_j\parallel^2.
\label{eq:3.2}
\end{align}
Therefore, we only need to choose an appropriate $\gamma_n^{\ast}>0$ such that
\begin{align}
	2\langle y_n,\sum\limits_{j=1}^sb_{j}f_j\rangle
+\gamma_n^{\ast}h\parallel\sum\limits_{j=1}^sb_{j}f_j\parallel^2\leq 0,
\label{eq:3.3}
\end{align}
which can guarantee
\begin{flalign}
	\parallel y_{n+1}^{\gamma^{\ast}}\parallel^2\leq \parallel y_{n}\parallel^2.   \label{eq:3.4}
\end{flalign}
It is worth mentioning that we cannot simply take
\begin{align}
	\gamma_n^{\ast}\leq\frac{-2\langle y_n,\sum\limits_{j=1}^sb_{j}f_j\rangle}
{h\parallel\sum\limits_{j=1}^sb_{j}f_j\parallel^2},
\label{eq:3.5}
\end{align}
because from $\langle y_n,\sum\limits_{j=1}^sb_{j}f_j\rangle=\mathcal{O}(1)$
and $h\parallel\sum\limits_{j=1}^sb_{j}f_j\parallel^2=\mathcal{O}(h)$, it can be seen that as $h$ approaches zero, the right-hand side of the inequality \eqref{eq:3.5} may approach infinity.

Next, we will carefully analyze the inequality \eqref{eq:3.3}.
First, if $\parallel\sum\limits_{j=1}^sb_{j}f_j\parallel^2=0$,
then $\langle y_n,\sum\limits_{j=1}^sb_{j}f_j\rangle=0$, and the inequality \eqref{eq:3.3} always holds.
Second, when $\frac{-2\langle y_n,\sum\limits_{j=1}^sb_{j}f_j\rangle}
{h\parallel\sum\limits_{j=1}^sb_{j}f_j\parallel^2}\geq 1$, if we take $\gamma_n^{\ast}=1$ (without relaxation), the inequality \eqref{eq:3.3} still holds.
Finally, when $\frac{-2\langle y_n,\sum\limits_{j=1}^sb_{j}f_j\rangle}
{h\parallel\sum\limits_{j=1}^sb_{j}f_j\parallel^2}< 1$,
taking $\gamma_n^{\ast}\leq\frac{-2\langle y_n,\sum\limits_{j=1}^sb_{j}f_j\rangle}
{h\parallel\sum\limits_{j=1}^sb_{j}f_j\parallel^2}$
ensures the inequality \eqref{eq:3.3}.

Based on the above analysis, we define $\gamma_n^{\ast}$ as
\begin{flalign}
\gamma_n^{\ast}=\left\{
\begin{aligned}
    &1, \quad &\parallel\sum\limits_{j=1}^sb_{j}f_j\parallel^2=0,\\
    &min\{\frac{-2\langle y_n,\sum\limits_{j=1}^sb_{j}f_j\rangle}
        {h\parallel\sum\limits_{j=1}^sb_{j}f_j\parallel^2}-\varepsilon,1\}, \quad
        &\parallel\sum\limits_{j=1}^sb_{j}f_j\parallel^2\neq0,
\end{aligned}
\right.
\label{eq:3.6}
\end{flalign}
where $\varepsilon$ is a small positive parameter. In what follows,
we take $\varepsilon=min\{0.1,~\parallel\sum\limits_{j=1}^sb_{j}f_j\parallel^2 h^p\}$, where $p$ is the order of the original RK method.

\begin{remark}
\label{rem1x}
It is not difficult to see from \eqref{eq:3.6} that the basic idea of our relaxation technique is that we modify the original RK method through the relaxation factor only when dissipativity is destroyed, while in cases where dissipativity is not destroyed, we retain the original RK method.
\end{remark}

%Next, we demonstrate that the relaxation factor $\gamma_n^{\ast}$ defined by \eqref{eq:3.6} tends to one as h approaches zero.

\begin{remark}
\label{rem1xx}
In \eqref{eq:3.6}, calculating $\gamma_n^{\ast}$ only requires two inner product operations each time, regardless of the order and stages of the original RK method.
However, according to \cite{ketcheson2019relaxation}, calculating $\gamma_n$ defined by \eqref{eq:2.5}
requires $s+1$ ($s$ is the number of stages of the original RK method) inner product operations each time.
This means that as long as $s\geq 2$, the cost of calculating $\gamma_n^{\ast}$ is lower than the cost of calculating $\gamma_n$.
This advantage becomes more pronounced in cases where $s$ is relatively large,
such as high-order explicit RK methods or explicit stabilized Runge-Kutta-Chebyshev methods (see, e.g., \cite{van1980internal,verwer1990convergence,tang2020improved}).
\end{remark}

In addition to the advantage of computational cost, our relaxation technique has another advantage,
namely that the deviation of $\gamma_n^{\ast}$ from one is usually smaller than the deviation of $\gamma_n$ from one.

\begin{theorem}
\label{thm1}
Let $a_{ij}, b_j$ denote the coefficients of an RK method of order $p$ and $f$ be a sufficiently smooth function.
If $\sum\limits_{j=1}^sb_{j}\langle k_j,f_j\rangle< 0$, then for sufficiently small $h>0$, we have
\begin{flalign}
	\mid\gamma_n^{\ast}-1\mid\leq \mid\gamma_n-1\mid,\label{eq:3.7}
\end{flalign}
where $\gamma_n^{\ast}$ defined by \eqref{eq:3.6} and $\gamma_n$ defined by \eqref{eq:2.5}
\end{theorem}

\begin{proof}
Note that
\begin{align}
	-2\langle y_n,\sum\limits_{j=1}^sb_{j}f_j\rangle
    &=2\langle k_j-y_n,\sum\limits_{j=1}^sb_{j}f_j\rangle-2\langle k_j,\sum\limits_{j=1}^sb_{j}f_j\rangle \nonumber\\
    &=2h\sum\limits_{i,j=1}^sb_{i}a_{ij}\langle f_i,f_j\rangle-2\sum\limits_{j=1}^sb_{j}\langle k_j,f_j\rangle,
\label{eq:3.8}
\end{align}
then if $\parallel\sum\limits_{j=1}^sb_{j}f_j\parallel^2\neq0$,
\begin{align}
    \frac{-2\langle y_n,\sum\limits_{j=1}^sb_{j}f_j\rangle}{h\parallel\sum\limits_{j=1}^sb_{j}f_j\parallel^2}-\varepsilon
    &=\frac{2\sum\limits_{i,j=1}^sb_{i}a_{ij}\langle f_i,f_j\rangle}{\parallel\sum\limits_{j=1}^sb_{j}f_j\parallel^2}
    -\frac{2\sum\limits_{j=1}^sb_{j}\langle k_j,f_j\rangle}{h\parallel\sum\limits_{j=1}^sb_{j}f_j\parallel^2}-\varepsilon  \nonumber\\
    &=\gamma_n-\frac{2\sum\limits_{j=1}^sb_{j}\langle k_j,f_j\rangle}{h\parallel\sum\limits_{j=1}^sb_{j}f_j\parallel^2}-\varepsilon.
\label{eq:3.9}
\end{align}
Combining the facts that $f$ is a sufficiently smooth function and $\sum\limits_{j=1}^sb_{j}\langle k_j,f_j\rangle< 0$,
it is not difficult to prove that $-\frac{2\sum\limits_{j=1}^sb_{j}\langle k_j,f_j\rangle}{h\parallel\sum\limits_{j=1}^sb_{j}f_j\parallel^2}=\mathcal{O}(h^{-1})$ and is positive.
Note that $\varepsilon=\mathcal{O}(h^p)$, then when $h$ is sufficiently small, it is easy to show that
\begin{align}
	-\frac{2\sum\limits_{j=1}^sb_{j}\langle k_j,f_j\rangle}{h\parallel\sum\limits_{j=1}^sb_{j}f_j\parallel^2}-\varepsilon>0.
\label{eq:3.10}
\end{align}
Based on \eqref{eq:3.6}, \eqref{eq:3.9} and \eqref{eq:3.10}, it can be concluded that \eqref{eq:3.7} holds.
\end{proof}

\begin{remark}
\label{rem1xxx}
It is precisely thanks to the conclusion \eqref{eq:3.7} that our RRK methods can exhibit advantages in robustness and computational accuracy.
Although in the proof of Theorem \ref{thm1} we need to assume that $h$ is sufficiently small,
the numerical results in Section \ref{sec.4} show that the conclusion \eqref{eq:3.7} holds for almost all admissible step-sizes $h$.
\end{remark}

\begin{remark}
\label{rem1x4}
If $b_j\geq 0$, $\sum\limits_{j=1}^sb_{j}=1$ (consistent condition) and the strict less-than sign is taken in inequality \eqref{eq:1.2} (strict dissipativity condition),
then $\sum\limits_{j=1}^sb_{j}\langle k_j,f_j\rangle< 0$ holds.
\end{remark}

\begin{theorem}
\label{thm2}
Let $a_{ij}, b_j$ denote the coefficients of an RK method of order $p\geq 1$ and $f$ be a sufficiently smooth function.
If $\sum\limits_{j=1}^sb_{j}\langle k_j,f_j\rangle< 0$, then for sufficiently small $h>0$, we have
\begin{flalign}
	\gamma_n^{\ast}=1. \label{eq:3.11}
\end{flalign}
\end{theorem}

\begin{proof}
Based on Lemma \ref{lem1}, we known that $\gamma_n=1+\mathcal{O}(h^{p-1})$.
Note that $\varepsilon=\mathcal{O}(h^p)$ and $-\frac{2\sum\limits_{j=1}^sb_{j}\langle k_j,f_j\rangle}{h\parallel\sum\limits_{j=1}^sb_{j}f_j\parallel^2}=\mathcal{O}(h^{-1})>0$.
Then, based on \eqref{eq:3.9}, when $h$ is sufficiently small, it is easy to show that
\begin{align}
	\frac{-2\langle y_n,\sum\limits_{j=1}^sb_{j}f_j\rangle}{h\parallel\sum\limits_{j=1}^sb_{j}f_j\parallel^2}-\varepsilon>1.
\label{eq:3.11x}
\end{align}
Based on \eqref{eq:3.6} and \eqref{eq:3.11x}, it can be concluded that \eqref{eq:3.11} holds.
\end{proof}

\begin{remark}
\label{rem1x5}
When the conditions of Theorem \ref{thm2} are satisfied and $h$ is sufficiently small, our relaxation methods will reduce to the original RK methods,
therefore, our relaxation methods preserve the convergence order of the original RK methods
in both the IDT ($y_{n+1}^{\gamma^{\ast}}$ as an approximation to $y(t_n+h)$) and RT ($y_{n+1}^{\gamma^{\ast}}$ as an approximation to $y(t_n+\gamma_n^{\ast}h)$) cases.
\end{remark}

\begin{remark}
\label{rem1}
For the conservative case ($\langle y,f(t,y)\rangle= 0$),
if we take
\begin{flalign}
\gamma_n^{\ast}=\left\{
\begin{aligned}
    &1, \quad &\parallel\sum\limits_{j=1}^sb_{j}f_j\parallel^2=0,\\
    &\frac{-2\langle y_n,\sum\limits_{j=1}^sb_{j}f_j\rangle}
        {h\parallel\sum\limits_{j=1}^sb_{j}f_j\parallel^2}, \quad
        &\parallel\sum\limits_{j=1}^sb_{j}f_j\parallel^2\neq 0,
\end{aligned}
\right.
\label{eq:3.12}
\end{flalign}
it can also be proved that the RRK method defined by \eqref{eq:3.1} and \eqref{eq:2.1}
is conservative ($\parallel y_{n+1}^{\gamma^{\ast}}\parallel^2= \parallel y_{n}\parallel^2$).
In fact, it is not difficult to prove that in this case,
the RRK method \eqref{eq:2.3} and the RRK method \eqref{eq:3.1} are equivalent. Since the conservation property of the RRK method \eqref{eq:2.3} has been discussed in detail in \cite{ketcheson2019relaxation}, we will not elaborate further here.
\end{remark}

\subsection{The second case}

When $\eta(y)$ is a general smooth convex function,
the relaxation factor $\gamma_n^{\ast}$ in \eqref{eq:3.1} will no longer have an explicit expression of the form \eqref{eq:3.6}.

\begin{definition}
\label{def1}
  If $\eta(y)$ is a general smooth convex function, the relaxation factor $\gamma_n^{\ast}$ is determined by the following two steps:

$\bullet$ \hangindent=2em \hangafter=1 if
$\eta(y_{n+1})\leq \eta(y_{n})$,
where $y_{n+1}$ is defined by \eqref{eq:2.2}, then set $\gamma_n^{\ast}=1$;

$\bullet$ \hangindent=2em \hangafter=1 if
$\eta(y_{n+1})> \eta(y_{n})$,
then set $\gamma_n^{\ast}=\gamma-\varepsilon$,
where $\varepsilon=min\{0.1, \frac{\mid\gamma\mid}{2}, Ch^p\}$ with the coefficient $C=C_0\Big{|} (\sum\limits_{j=1}^sb_{j}f_j)^T\eta''(y_n)(\sum\limits_{j=1}^sb_{j}f_j) \Big{|}$ ($C_0>0$ is independent of $h$),
and $\gamma$ is a root of the equation
\begin{flalign}
	r^{\ast}(\gamma)=0,~~~~r^{\ast}(\gamma)=\eta(y_n+\gamma h\sum\limits_{j=1}^sb_{j}f_j)-\eta(y_{n}).  \label{eq:3.13}
\end{flalign}
\end{definition}

 Obviously, if the equation \eqref{eq:3.13} has a positive root $\gamma>0$,
then the $\gamma_n^{\ast}$ determined by the Definition \ref{def1} can ensure the inequality
\begin{flalign}
	\eta(y_{n+1}^{\gamma^{\ast}})\leq \eta(y_{n}).  \label{eq:3.14}
\end{flalign}

\begin{theorem}
\label{thm3}
If $\eta(y_{n+1})> \eta(y_{n})$, the coefficients $b_j\geq0,~j=1,2,\dots,s$, and the equation $r(\gamma)=0$ with $r(\gamma)$ defined by \eqref{eq:2.13}
has a positive root $\bar{\gamma}>0$, then the equation $r^{\ast}(\gamma)=0$ defined by \eqref{eq:3.13} has a positive root $\hat{\gamma}>0$ and
\begin{flalign}
	0<\bar{\gamma}\leq\hat{\gamma}<1.  \label{eq:3.15}
\end{flalign}
\end{theorem}

\begin{proof}
Combining \eqref{eq:2.13} and \eqref{eq:3.13} yields
\begin{flalign}
	r^{\ast}(\bar{\gamma})=r(\bar{\gamma})+\bar{\gamma}h\sum\limits_{j=1}^sb_{j}\langle \eta'(k_j), f_j\rangle, \label{eq:3.16}
\end{flalign}
then
\begin{flalign}
	r^{\ast}(\bar{\gamma})=\bar{\gamma} h\sum\limits_{j=1}^sb_{j}\langle \eta'(k_j), f_j\rangle\leq 0. \label{eq:3.17}
\end{flalign}
Note that $\eta(y_{n+1})> \eta(y_{n})$ implies $r^{\ast}(1)>0$.
Therefore, the equation $r^{\ast}(\gamma)=0$ has a positive root in $[\bar{\gamma},1)$.
\end{proof}

\begin{theorem}
\label{thm4}
Let $a_{ij}, b_j$ denote the coefficients of an RK method of order $p\geq 1$ and $f$ be a sufficiently smooth function.
If $b_j\geq 0$ and $\langle \eta'(y_n), f(t_n, y_n)\rangle< 0$, then when $h>0$ is small enough, for $\gamma_n^{\ast}$ defined by Definition \ref{def1}, we have
\begin{flalign}
	\gamma_n^{\ast}=1.  \label{eq:3.18}
\end{flalign}
\end{theorem}

\begin{proof}
According to the Taylor expansion formula and \eqref{eq:2.1}, we have
\begin{flalign}
	\eta(y_{n+1})&=\eta(y_n+h\sum\limits_{j=1}^sb_{j}f_j) \nonumber\\
                 &=\eta(y_n)+h\sum\limits_{j=1}^sb_{j}\langle \eta'(y_n), f_j\rangle+\mathcal{O}(h^2) \nonumber\\
                 &=\eta(y_n)+h\sum\limits_{j=1}^sb_{j}\langle \eta'(y_n), f(t_n,y_n)+\mathcal{O}(h)\rangle+\mathcal{O}(h^2) \nonumber\\
                 &=\eta(y_n)+h\sum\limits_{j=1}^sb_{j}\langle \eta'(y_n), f(t_n,y_n)\rangle+\mathcal{O}(h^2). \label{eq:3.19}
\end{flalign}
Note that $b_j\geq 0$, $\sum\limits_{j=1}^sb_{j}=1$ and $\langle \eta'(y_n), f(t_n, y_n)\rangle< 0$,
then for sufficiently small $h>0$, it is not difficult to prove that
\begin{flalign}
	\eta(y_{n+1})< \eta(y_{n}).  \label{eq:3.20}
\end{flalign}
By Definition \ref{def1} and \eqref{eq:3.20}, it follows that the conclusion \eqref{eq:3.18} holds.
\end{proof}

\begin{remark}
\label{rem2}
According to Definition \ref{def1}, our relaxation technique only requires solving the equation $r^{\ast}(\gamma)=0$ when the trigger condition $\eta(y_{n+1})> \eta(y_{n})$ holds, it is not necessary to solve it at every step. In practical computations, the condition $\eta(y_{n+1})> \eta(y_{n})$ is usually triggered only at a small number of steps, therefore, our relaxation technique rarely needs to solve the equation, especially when the step-size is small. Moreover, the relaxation technique in \cite{ranocha2020relaxation} requires $s$ derivative evaluations of $\eta(y)$ at each step, whereas our new relaxation technique does not require any derivative evaluations of
$\eta(y)$. The above two points indicate that the computational cost required by our relaxation technique in determining the relaxation factor is less than that of the relaxation technique in \cite{ranocha2020relaxation}.
\end{remark}

\begin{remark}
\label{rem3}
Since our RRK methods have the same structure as the RRK methods in \cite{ketcheson2019relaxation, ranocha2020relaxation},
our RRK methods can also inherit the strong stability preservation (SSP) property of the original RK methods.
\end{remark}

\section{Numerical examples}
\label{sec.4}

In this section, we will demonstrate the practical performance of our new relaxation technique through several numerical examples.

We use the following three explicit RK methods as test methods.
\begin{itemize}
 \item SSP RK(10,2): ten-stage, optimal second-order SSP method (see \cite{MR1921666}).
 \item SSP RK(3,3): three-stage, third-order SSP method (see \cite{gottliebs1998total, gottlieb2001strong}).
\item  RK(4,4): classical four-stage, fourth-order method.
\end{itemize}
For simplicity, we choose explicit methods as test methods. It should be noted that our relaxation technique is also applicable to implicit RK methods.

To distinguish, we will refer to the RRK methods with the relaxation technique in \cite{ketcheson2019relaxation, ranocha2020relaxation} as RRK methods, and the RRK methods with our new relaxation technique as NRRK methods.
For example, the two relaxed versions of RK(4,4) will be denoted as RRK(4,4) and NRRK(4,4), respectively.
In addition, we use `$Exact$' to denote the `true solution" or the `reference solution' computed by the SSP RK(3,3) method with a very small step-size.

For the relaxation methods, in the case of RT, to prevent infinite loops caused by relaxation factors less than or equal to 0, we set the loop to terminate once the relaxation factor is less than $10^{-16}$.

\begin{example}
\label{ex1}
We consider a linear dissipative autonomous problem
$y' = Ay$ with nonnormal right-hand side introduced by \cite{MR3690156}
\begin{equation}
\begin{bmatrix} y_1 \\ y_2 \\ y_3 \end{bmatrix}' = \begin{bmatrix} -1 & -2 & -2 \\ 0 & -1 & -2 \\ 0 & 0 & -1 \end{bmatrix} \begin{bmatrix} y_1 \\ y_2 \\ y_3 \end{bmatrix}.
\label{eq:4.1}
\end{equation}
As shown in \cite{MR3690156}, the classical four-stage and fourth-order method RK(4,4) is not dissipativity preserving with respect to $\eta(y)=\|y\|^2$ for this problem.
\end{example}

\begin{figure}[]
  \centering
    % ��һ��������ͼ
    \begin{minipage}[b]{0.48\textwidth}
        \centering
        \includegraphics[width=0.8\linewidth]{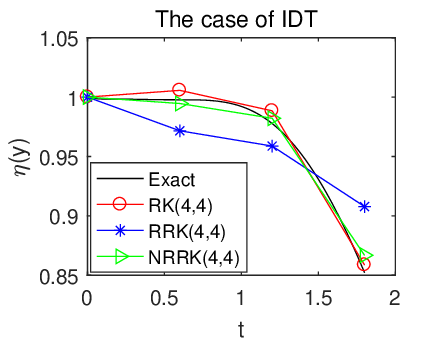}
    \end{minipage}
    \hfill
    \begin{minipage}[b]{0.48\textwidth}
        \centering
        \includegraphics[width=0.8\linewidth]{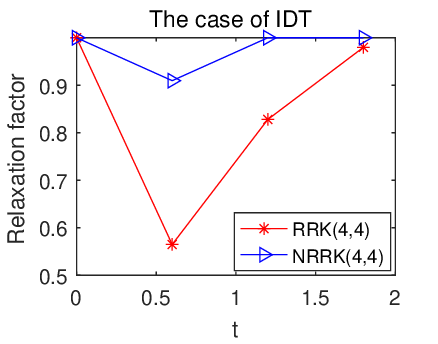}
    \end{minipage}

    \vspace{1.5ex}   % ����֮���Ĵ�ֱ����

    % �ڶ���������ͼ
    \begin{minipage}[b]{0.48\textwidth}
        \centering
        \includegraphics[width=0.8\linewidth]{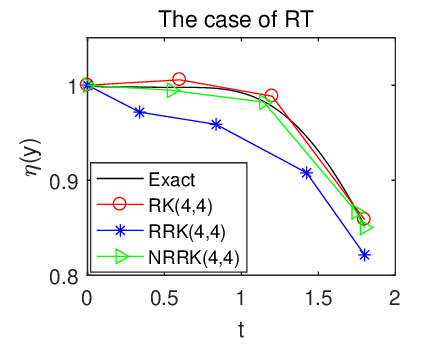}
    \end{minipage}
    \hfill
    \begin{minipage}[b]{0.48\textwidth}
        \centering
        \includegraphics[width=0.8\linewidth]{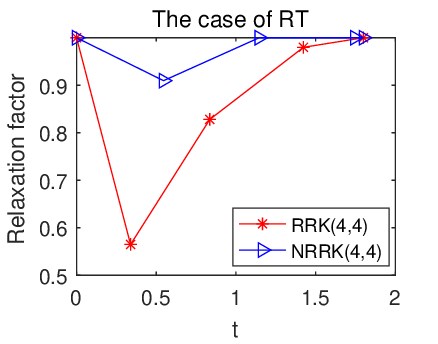}
    \end{minipage}

    \caption{~The results of Example \ref{ex1} with $h=0.6$.}
    \label{fig:L11}
\end{figure}

\begin{figure}[]
  \centering
    % ��һ��������ͼ
    \begin{minipage}[b]{0.48\textwidth}
        \centering
        \includegraphics[width=0.8\linewidth]{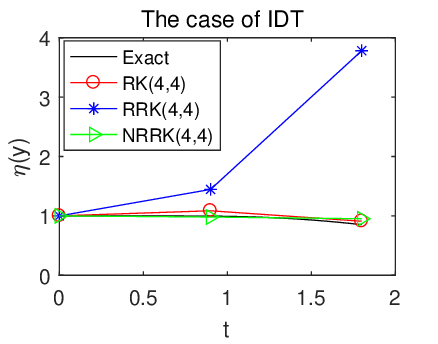}
    \end{minipage}
    \hfill
    \begin{minipage}[b]{0.48\textwidth}
        \centering
        \includegraphics[width=0.8\linewidth]{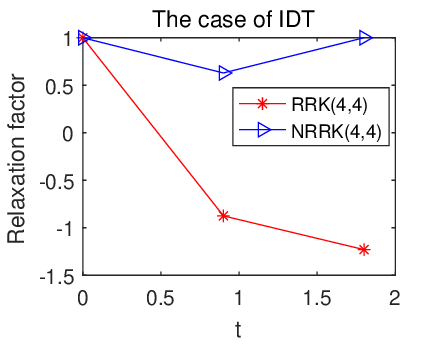}
    \end{minipage}

    \vspace{1.5ex}   % ����֮���Ĵ�ֱ����

    % �ڶ���������ͼ
    \begin{minipage}[b]{0.48\textwidth}
        \centering
        \includegraphics[width=0.8\linewidth]{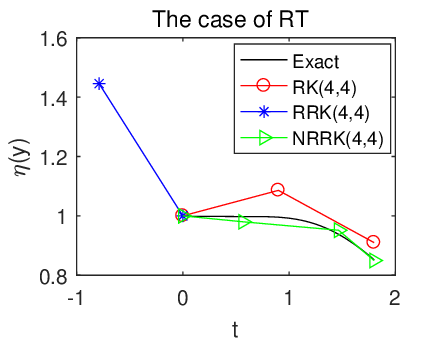}
    \end{minipage}
    \hfill
    \begin{minipage}[b]{0.48\textwidth}
        \centering
        \includegraphics[width=0.8\linewidth]{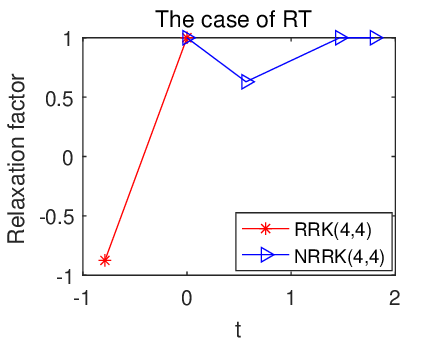}
    \end{minipage}

    \caption{~The results of Example \ref{ex1} with $h=0.9$.}
    \label{fig:L12}
\end{figure}

Let $y_0=[0.2698;-0.7454;0.6096]$ and $T=1.8$, the corresponding numerical results are shown in Figures \ref{fig:L11} and \ref{fig:L12}.

In the case of $h=0.6$, the classical method RK(4,4) is not dissipativity preserving, while both the relaxation methods RRK(4,4) and NRRK(4,4) are dissipativity preserving. Moreover, as shown in Figure \ref{fig:L11},
the results of method NRRK(4,4) are closer to the true situation than those of method RRK(4,4).
Additionally, from the subplots on the right side of Figure \ref{fig:L11}, it can be observed that, in both the IDT and RT cases, the relaxation factor of method NRRK(4,4) deviates from 1 to a significantly lesser extent than that of method RRK(4,4).
This well confirms the result of Theorem \ref{thm1}.

In the case of $h=0.9$, the method RK(4,4) is still not dissipativity preserving, the method RRK(4,4) becomes unstable due to the relaxation factor being less than 0 (in both the IDT and RT cases), while our method NRRK(4,4) is still dissipativity preserving (see Figure \ref{fig:L12}). This indicates that our relaxation method NRRK(4,4) is more robust than the relaxation method RRK(4,4) in solving this problem.

\begin{example}
\label{ex2}
 Consider the Burgers' equation \cite{li2023implicit}
\begin{equation}
    u_t =\alpha u_{xx} + \beta uu_x, \quad\quad t\in(0,T],~x\in(-1,1),
\label{eq:4.2}
\end{equation}
with periodic boundary conditions and initial condition $u(0,x) = \cos(\pi x)$.
\end{example}

We divide the interval of the spatial variable $x$ into $M$ equal parts and use $h_x$ to represent the spatial grid size.
Let $x_j = -1 + jh_x, ~j = 0, \dots, M$, $u_j(t) \approx u(t, x_j)$,
and the terms $u_{xx}, uu_x$ be approximated by the following formulas
\[
   \begin{array}{llll}
    u_{xx}(t,x_j) \approx \frac{-u_{j+2} + 16u_{j+1} - 30u_j + 16u_{j-1} - u_{j-2}}{12h_x^2}, \\ [0.2cm]
    uu_x(t, x_j) \approx \frac{4}{3}\varphi_{1,j} - \frac{1}{3}\varphi_{2,j},
    \end{array}
\]
where $\varphi_{1,j} = \frac{(u_{j+1}+u_j+u_{j-1})(u_{j+1}-u_{j-1})}{6h_x}$ and $\varphi_{2,j} = \frac{(u_{j+2}+u_j+u_{j-2})(u_{j+2}-u_{j-2})}{12h_x}$.
This yields the following ODE
\begin{equation}
    y'(t)=\alpha Ay(t)+\beta F,   \label{eq:4.3}
\end{equation}
where $y(t)= [u_1(t), u_2(t), \dots, u_M(t)]^T, F = [F_1, F_2, \dots, F_{M}]^T$ with $F_j = \frac{4}{3}\varphi_{1,j} - \frac{1}{3}\varphi_{2,j}$, and
\[
A = \frac{1}{12h_x^2}
\begin{bmatrix}
-30 & 16 & -1 & & & -1 & 16 \\
16 & -30 & 16 & -1 & & & -1 \\
-1 & 16 & -30 & 16 & -1 & & \\
& \ddots & \ddots & \ddots & \ddots & \ddots & \\
& & -1 & 16 & -30 & 16 & -1 \\
-1 & & & -1 & 16 & -30 & 16 \\
16 & -1 & & & -1 & 16 & -30
\end{bmatrix}_{M \times M}.
\]
Let $\eta(y)=h_x\parallel y\parallel^2$,
it is not difficult to verify that the equation \eqref{eq:4.3} is dissipative with respect to $\eta(y)$.

\begin{figure}[]
  \centering
    % ��һ��������ͼ
    \begin{minipage}[b]{0.32\textwidth}
        \centering
        \includegraphics[width=1.0\linewidth]{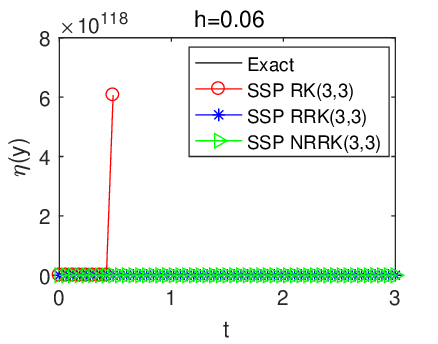}
    \end{minipage}
    \hfill
    \begin{minipage}[b]{0.32\textwidth}
        \centering
        \includegraphics[width=1.0\linewidth]{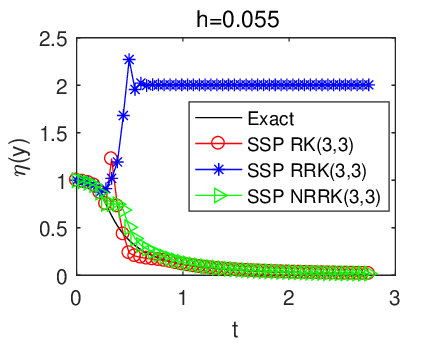}
    \end{minipage}
    \hfill
    \begin{minipage}[b]{0.32\textwidth}
        \centering
        \includegraphics[width=1.0\linewidth]{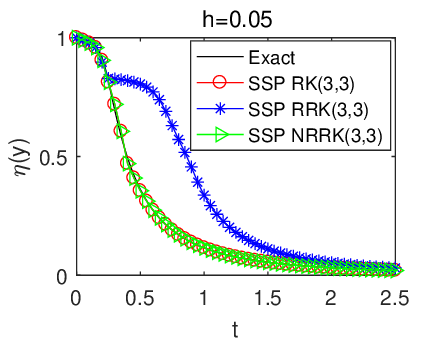}
    \end{minipage}

    \vspace{1.5ex}   % ����֮���Ĵ�ֱ����

    % �ڶ���������ͼ
    \begin{minipage}[b]{0.32\textwidth}
        \centering
        \includegraphics[width=1.0\linewidth]{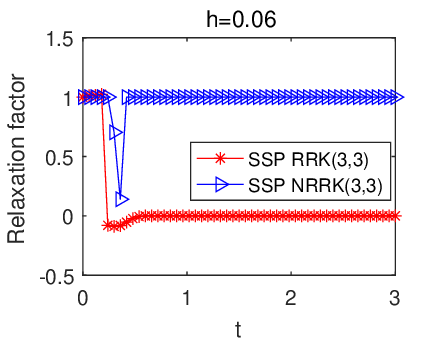}
    \end{minipage}
    \hfill
    \begin{minipage}[b]{0.32\textwidth}
        \centering
        \includegraphics[width=1.0\linewidth]{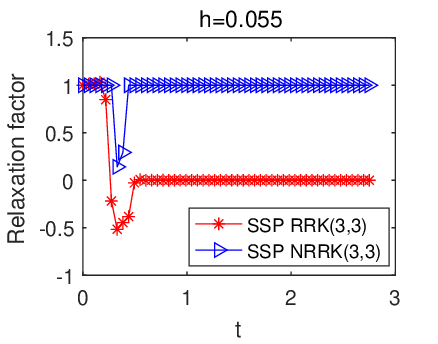}
    \end{minipage}
    \hfill
    \begin{minipage}[b]{0.32\textwidth}
        \centering
        \includegraphics[width=1.0\linewidth]{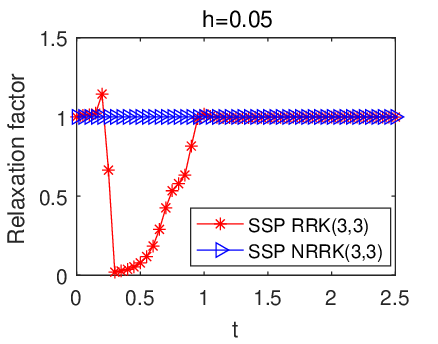}
    \end{minipage}

    \caption{~The results of Example \ref{ex2} in the case of IDT: $\eta(y)$ and relaxation factor.}
    \label{fig:L21}
\end{figure}

\begin{figure}[]
  \centering
    % ��һ��������ͼ
    \begin{minipage}[b]{0.32\textwidth}
        \centering
        \includegraphics[width=1.0\linewidth]{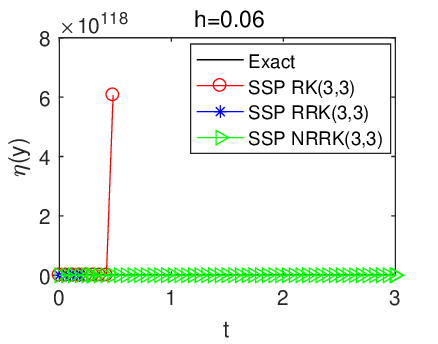}
    \end{minipage}
    \hfill
    \begin{minipage}[b]{0.32\textwidth}
        \centering
        \includegraphics[width=1.0\linewidth]{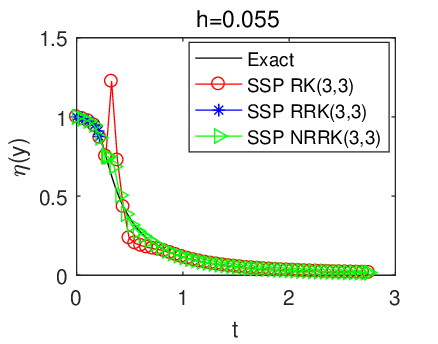}
    \end{minipage}
    \hfill
    \begin{minipage}[b]{0.32\textwidth}
        \centering
        \includegraphics[width=1.0\linewidth]{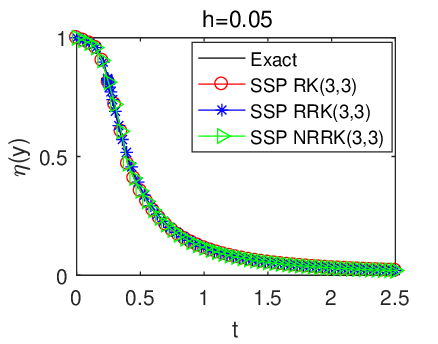}
    \end{minipage}

    \vspace{1.5ex}   % ����֮���Ĵ�ֱ����

    % �ڶ���������ͼ
    \begin{minipage}[b]{0.32\textwidth}
        \centering
        \includegraphics[width=1.0\linewidth]{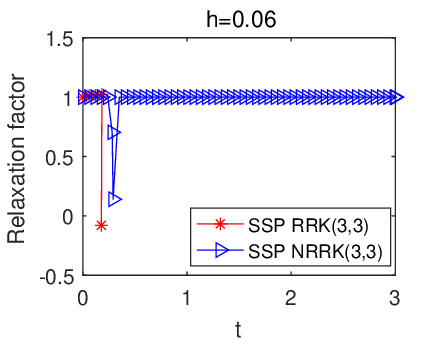}
    \end{minipage}
    \hfill
    \begin{minipage}[b]{0.32\textwidth}
        \centering
        \includegraphics[width=1.0\linewidth]{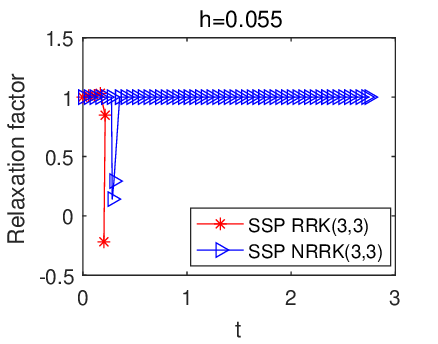}
    \end{minipage}
    \hfill
    \begin{minipage}[b]{0.32\textwidth}
        \centering
        \includegraphics[width=1.0\linewidth]{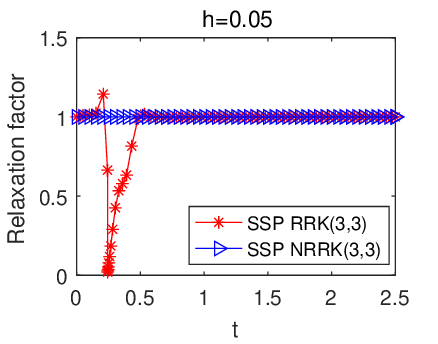}
    \end{minipage}

    \caption{~The results of Example \ref{ex2} in the case of RT: $\eta(y)$ and relaxation factor.}
    \label{fig:L22}
\end{figure}

We first compare the robustness (or stability) of two classes of relaxation methods in Example \ref{ex2}.
To avoid too many similar figures, we only present the comparison results of the relevant relaxation methods based on the method SSP RK(3,3).
Let $M=50, \alpha=0.01, \beta=2, T=50h$, the corresponding numerical results are shown in Figures \ref{fig:L21} and \ref{fig:L22}.

The original method SSP RK(3,3) exhibits blow-up of the numerical solution in the case of $h=0.06$, loses dissipativity in the case of $h=0.055$,
and is stable and feasible only in the case of $h=0.05$ (see Figures \ref{fig:L21} and \ref{fig:L22}).
The relaxation method SSP RRK(3,3) (including both the IDT and RT cases) is unstable in the cases of $h=0.06$ and $h=0.055$ due to the relaxation factor being less than 0, and is only marginally feasible in the case of $h=0.05$.
Fortunately, our relaxation method SSP NRRK(3,3) (including both the IDT and RT cases) is stable and feasible in all three step sizes.

\begin{figure}[]
  \centering
    % ��һ��������ͼ
    \begin{minipage}[b]{0.32\textwidth}
        \centering
        \includegraphics[width=1.0\linewidth]{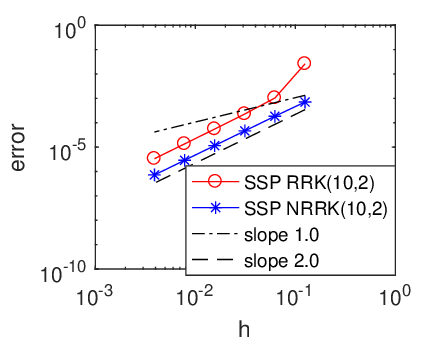}
    \end{minipage}
    \hfill
    \begin{minipage}[b]{0.32\textwidth}
        \centering
        \includegraphics[width=1.0\linewidth]{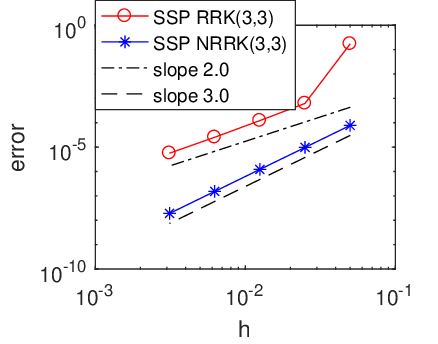}
    \end{minipage}
    \hfill
    \begin{minipage}[b]{0.32\textwidth}
        \centering
        \includegraphics[width=1.0\linewidth]{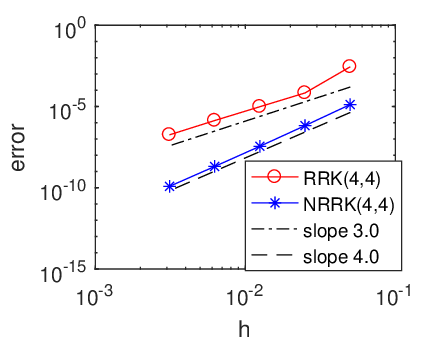}
    \end{minipage}

    \vspace{1.5ex}   % ����֮���Ĵ�ֱ����

    % �ڶ���������ͼ
    \begin{minipage}[b]{0.32\textwidth}
        \centering
        \includegraphics[width=1.0\linewidth]{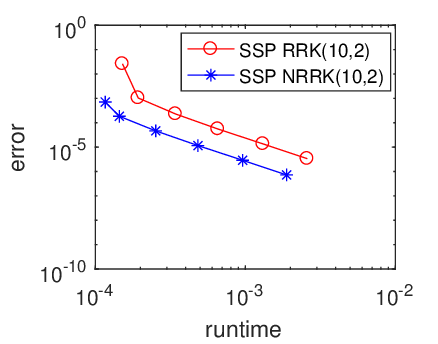}
    \end{minipage}
    \hfill
    \begin{minipage}[b]{0.32\textwidth}
        \centering
        \includegraphics[width=1.0\linewidth]{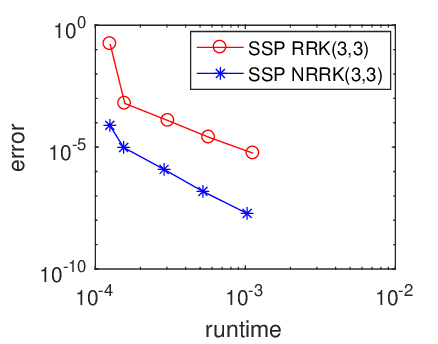}
    \end{minipage}
    \hfill
    \begin{minipage}[b]{0.32\textwidth}
        \centering
        \includegraphics[width=1.0\linewidth]{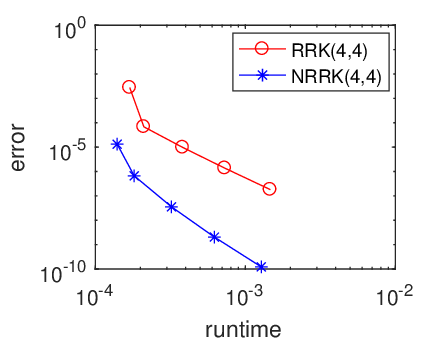}
    \end{minipage}

    \caption{~Comparison of the accuracy and efficiency of two classes of relaxation methods in the case of IDT for Example \ref{ex2}.}
    \label{fig:L23}
\end{figure}

\begin{figure}[]
  \centering
    % ��һ��������ͼ
    \begin{minipage}[b]{0.32\textwidth}
        \centering
        \includegraphics[width=1.0\linewidth]{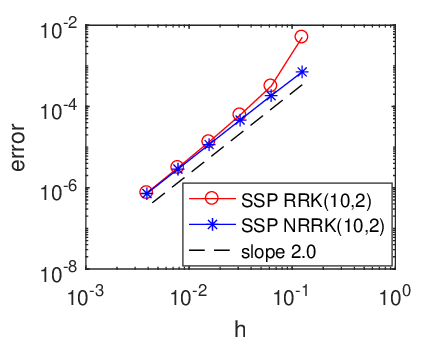}
    \end{minipage}
    \hfill
    \begin{minipage}[b]{0.32\textwidth}
        \centering
        \includegraphics[width=1.0\linewidth]{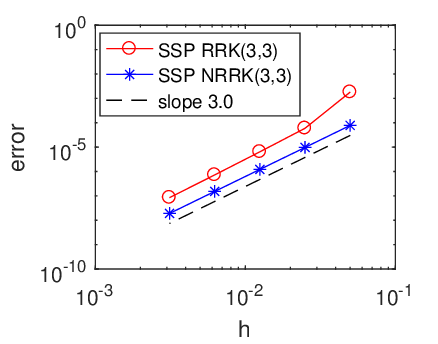}
    \end{minipage}
    \hfill
    \begin{minipage}[b]{0.32\textwidth}
        \centering
        \includegraphics[width=1.0\linewidth]{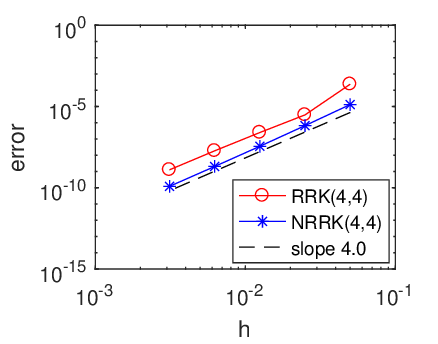}
    \end{minipage}

    \vspace{1.5ex}   % ����֮���Ĵ�ֱ����

    % �ڶ���������ͼ
    \begin{minipage}[b]{0.32\textwidth}
        \centering
        \includegraphics[width=1.0\linewidth]{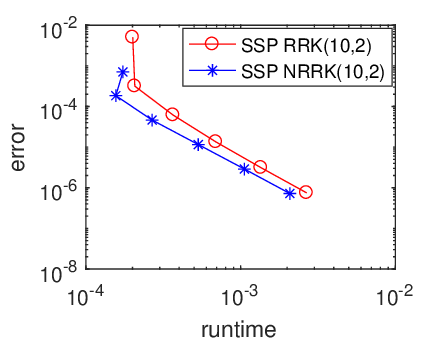}
    \end{minipage}
    \hfill
    \begin{minipage}[b]{0.32\textwidth}
        \centering
        \includegraphics[width=1.0\linewidth]{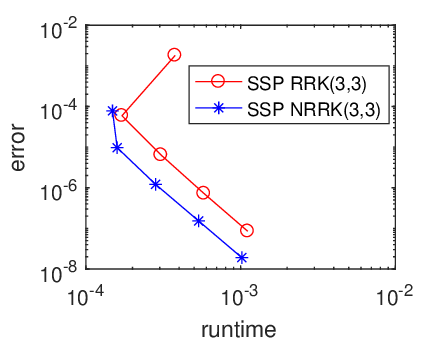}
    \end{minipage}
    \hfill
    \begin{minipage}[b]{0.32\textwidth}
        \centering
        \includegraphics[width=1.0\linewidth]{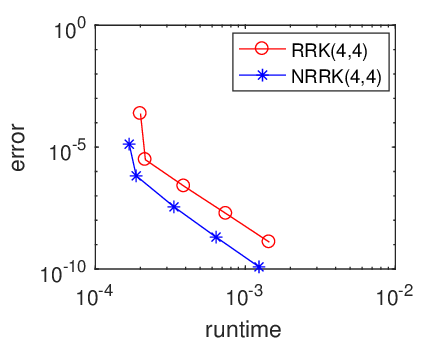}
    \end{minipage}

    \caption{~Comparison of the accuracy and efficiency of two classes of relaxation methods in the case of RT for Example \ref{ex2}.}
    \label{fig:L24}
\end{figure}

Next, we compare the accuracy and efficiency of two classes of relaxation methods.
Let $M=50, \alpha=0.01, \beta=2, T=1$, we can obtain Figures \ref{fig:L23} and \ref{fig:L24}.
We can observe from Figure \ref{fig:L23} that our NRRK methods can still preserve the convergence order of the original RK methods in the IDT case.
However, in the case of IDT, the RRK methods may exhibit order reduction (see the results of SSP RRK(3,3) and RRK(4,4)).
Therefore, in the case of IDT, our NRRK methods have significant advantages in terms of computational accuracy compared with the RRK methods.
In addition, due to our NRRK methods typically having lower computational costs (or at least equivalent costs), our NRRK methods also have significant advantages in terms of computational efficiency
(see the three subplots below Figure \ref{fig:L23}).

In the case of RT, although the RRK methods no longer exhibit order reduction,
the relaxation factor of our NRRK methods is usually closer to 1 (i.e., with a smaller perturbation),
therefore, our NRRK methods still have an advantage in accuracy, consequently, also an advantage in efficiency (see Figure \ref{fig:L24}).

\begin{example}
\label{ex3}
Consider the linear heat equation with variable coefficients
\begin{flalign}	
&u_t=\alpha(t)u_{xx},~~~~\alpha(t)=0.05+0.1e^{-t},~~~~t\in(0,T],~x\in(0,1),\nonumber \\
&u_x(t,0)=u_x(t,1)=0, \nonumber \\
&u(0,x)= u_0(x), ~~~~~~~~
u_0(x)=\left\{
\begin{aligned}
    &1, \quad &\frac{1}{3}<x<\frac{2}{3},\\
    &0, \quad & else.
\end{aligned}
\right.
\label{eq:4.4}
\end{flalign}
Let $L(u)=\frac{1}{2}\int_0^1u_x^2 dx$,
it is not difficult to verify that the equation \eqref{eq:4.4} is dissipative with respect to $L(u)$.
\end{example}

Using the second-order central difference formula to discretize the diffusion term and populating the ghost node values $u_{-1}(t)=u_1(t), u_{M+1}(t)=u_{M-1}(t)$ yields
 \begin{flalign}
 	y'(t)=\alpha(t)Ay(t),   \label{eq:4.5}
 \end{flalign}
 with $y(t)= [u_0(t), u_1(t), \dots, u_M(t)]^T$ and
\[
A = \frac{1}{h_x^2}
\begin{bmatrix}
-2 & 2 & & & & \\
 1& -2 & 1 & & & \\
& \ddots & \ddots & \ddots & & \\
& & 1 & -2 & 1 & \\
& & & 2 & -2 &
\end{bmatrix}_{(M+1)\times (M+1)}.
\]
Let $\eta(y)=\frac{h_x}{2}\sum\limits_{i=0}^{M-1}(\frac{y_{i+1}-y_i}{h_x})^2$,
it can be verified that the equation \eqref{eq:4.5} is dissipative with respect to $\eta(y)$.
Define
\[
B = \frac{1}{h_x}
\begin{bmatrix}
1 & -1 & & & & \\
 -1& 2 & -1 & & & \\
 & \ddots & \ddots & \ddots &&  \\
 &  & -1 & 2 &-1& \\
 & &  & -1 &1&
\end{bmatrix}_{(M+1)\times (M+1)},
\]
then $\eta(y)$ can be rewritten as
$
\eta(y)=\|y\|_B^2=\frac{1}{2}y^TBy.
$

According to the results of Theorem \ref{thm2} and Remark \ref{rem1x5}, in the IDT case, our NRRK methods have a very definite advantage in both accuracy and efficiency compared to the RRK methods.
The previous example also effectively validated this conclusion.
Therefore, starting from the current example, we mainly compare the performance of the two class of relaxation methods in the case of RT.

\begin{figure}[]
  \centering
    % ��һ��������ͼ
    \begin{minipage}[b]{0.32\textwidth}
        \centering
        \includegraphics[width=1.0\linewidth]{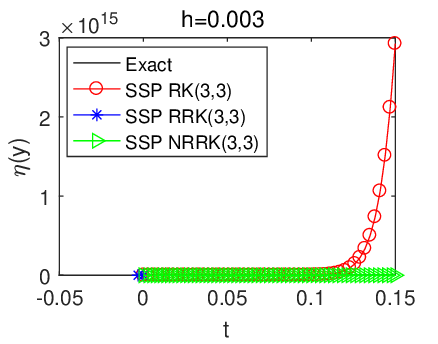}
    \end{minipage}
    \hfill
    \begin{minipage}[b]{0.32\textwidth}
        \centering
        \includegraphics[width=1.0\linewidth]{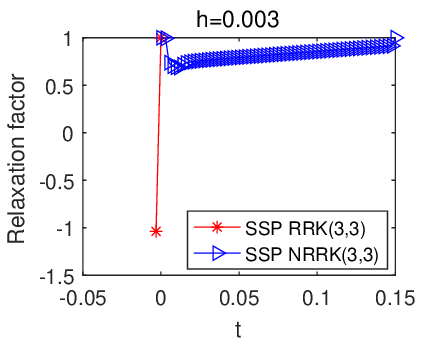}
    \end{minipage}
    \hfill
    \begin{minipage}[b]{0.32\textwidth}
        \centering
        \includegraphics[width=1.0\linewidth]{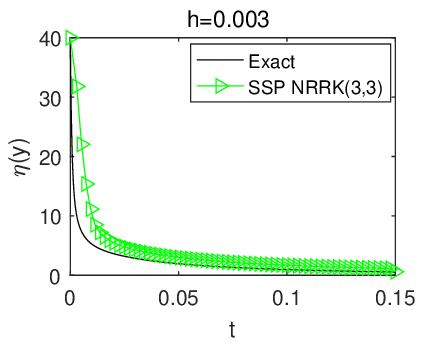}
    \end{minipage}

    \caption{~The results of Example \ref{ex3} in the case of RT: $\eta(y)$ and relaxation factor.}
    \label{fig:L31}
\end{figure}

\begin{figure}[]
  \centering
    % ��һ��������ͼ
    \begin{minipage}[b]{0.48\textwidth}
        \centering
        \includegraphics[width=0.85\linewidth]{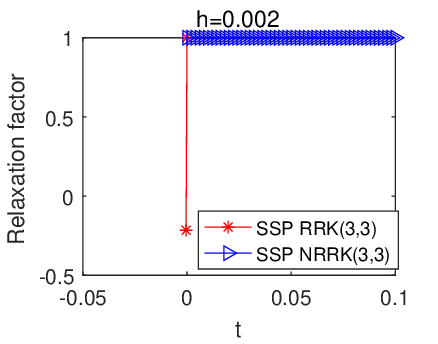}
    \end{minipage}
    \hfill
    \begin{minipage}[b]{0.48\textwidth}
        \centering
        \includegraphics[width=0.85\linewidth]{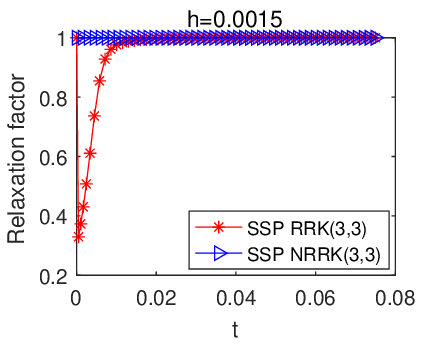}
    \end{minipage}

    \caption{~Comparison of the relaxation factor of two classes of relaxation methods in the case of RT for Example \ref{ex3}.}
    \label{fig:L32}
\end{figure}

Let $M=40, T=50h$, we can obtain Figures \ref{fig:L31} and \ref{fig:L32}.
As can be seen from Figure \ref{fig:L31}, when $h = 0.003$, the original method SSP RK(3,3) blows up, the relaxation method SSP RRK(3,3) is unstable (relaxation factor less than 0),
while our relaxation method SSP NRRK(3,3) is feasible and dissipative.
Taking Figures \ref{fig:L31} and \ref{fig:L32} together, it can be observed that the allowable time step-size range of our method SSP NRRK(3,3) is twice as large as that of method SSP RRK(3,3) for Example \ref{ex3}.
When $h = 0.002$, the relaxation factor of our method SSP NRRK(3,3) is always 1, which means that the original method SSP RK(3,3) is also stable and feasible in this case,
however, the relaxation method SSP RRK(3,3) is unstable in this situation.
This phenomenon indicates that, in some cases, the relaxation technique proposed in \cite{ketcheson2019relaxation, ranocha2020relaxation} may cause an originally stable method to become unstable after a relaxation factor is added.
Fortunately, our relaxation factor selection technique can unconditionally prevent this phenomenon.

\begin{figure}[]
  \centering
    % ��һ��������ͼ
    \begin{minipage}[b]{0.32\textwidth}
        \centering
        \includegraphics[width=1.0\linewidth]{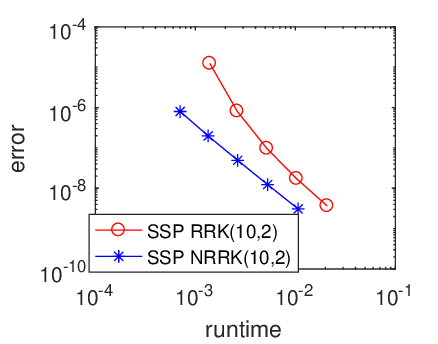}
    \end{minipage}
    \hfill
    \begin{minipage}[b]{0.32\textwidth}
        \centering
        \includegraphics[width=1.0\linewidth]{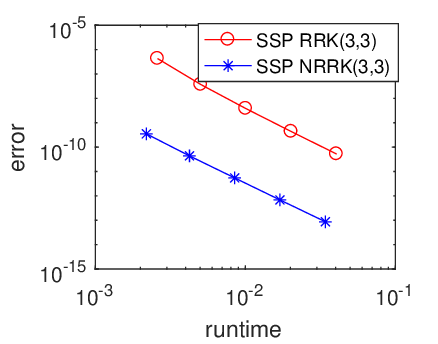}
    \end{minipage}
    \hfill
    \begin{minipage}[b]{0.32\textwidth}
        \centering
        \includegraphics[width=1.0\linewidth]{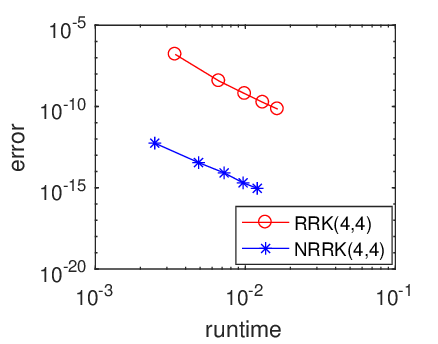}
    \end{minipage}

    \caption{~Comparison of the efficiency of two classes of relaxation methods in the case of RT for Example \ref{ex3}.}
    \label{fig:L33}
\end{figure}

Let $M=40, T=1$, we can obtain Figure \ref{fig:L33}, which shows that our NRRK methods are more efficient than the RRK methods,
and that the advantage seems to become more pronounced as the order of the method increases.
Due to the linear nature of the equation in this example, the computational cost of the inner product (or quadratic form) cannot be ignored.
Therefore, the cost advantage of our relaxation methods, which only require two inner product operations per step, will be well demonstrated when $s$ is large.
Specifically, it is not difficult to see from the first subplot of Figure \ref{fig:L33} that the horizontal axis coordinates of the corresponding nodes in our method SSP NRRK(10,2) are smaller,
which means that, at the same step size, our method requires less computation time.

\begin{example}
\label{ex4}
Consider the porous medium equation
\begin{flalign}	
&u_t=\alpha v_{xx},~~v=u^3,~~~~t\in(0,T],~x\in(0,1),\nonumber \\
&u_x(t,0)=u_x(t,1)=0, \nonumber \\
&u(0,x)= u_0(x),~~~~~~~~
u_0(x)=\left\{
\begin{aligned}
    &1, \quad &\frac{1}{3}<x<\frac{2}{3},\\
    &0.2, \quad & else.
\end{aligned}
\right.
\label{eq:4.6}
\end{flalign}
Let $L(u)=\frac{1}{2}\int_0^1u^3 dx$,
it is not difficult to verify that the equation \eqref{eq:4.6} is dissipative with respect to $L(u)$ if $u\geq0$.
\end{example}

Using the second-order central difference formula to discretize $v_{xx}$ and populating the ghost node values $u_{-1}(t)=u_0(t), u_{M+1}(t)=u_M(t)$ yields
 \begin{flalign}
 	y'(t)=\alpha Ay^3(t),   \label{eq:4.7}
 \end{flalign}
 with $y(t)= [u_0(t), u_1(t), \dots, u_M(t)]^T$ and
\[
A = \frac{1}{h_x^2}
\begin{bmatrix}
-1 & 1 & & & & \\
 1& -2 & 1 & & & \\
& \ddots & \ddots & \ddots & & \\
& & 1 & -2 & 1 & \\
& & & 1 & -1 &
\end{bmatrix}_{(M+1)\times (M+1)}.
\]
Let $\eta(y)=\frac{h_x}{2}\sum\limits_{i=0}^{M}y_i^3$,
it is not difficult to verify that, when $y_i\geq 0$, $\eta(y)$ is convex and the equation \eqref{eq:4.7} is dissipative with respect to $\eta(y)$.

\begin{figure}[]
  \centering
    % ��һ��������ͼ
    \begin{minipage}[b]{0.32\textwidth}
        \centering
        \includegraphics[width=1.0\linewidth]{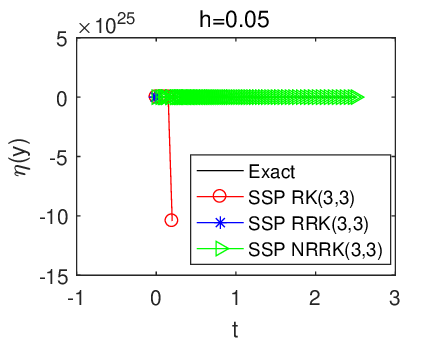}
    \end{minipage}
    \hfill
    \begin{minipage}[b]{0.32\textwidth}
        \centering
        \includegraphics[width=1.0\linewidth]{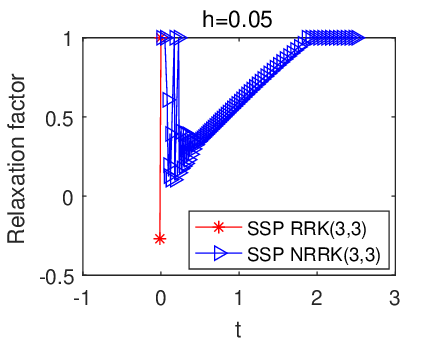}
    \end{minipage}
    \hfill
    \begin{minipage}[b]{0.32\textwidth}
        \centering
        \includegraphics[width=1.0\linewidth]{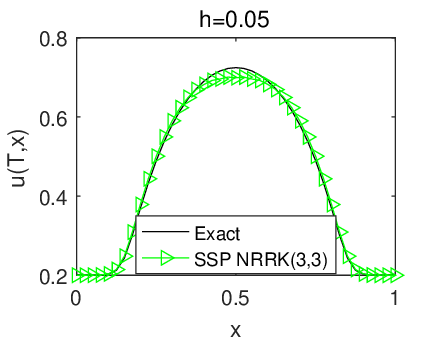}
    \end{minipage}

    \caption{~The results of Example \ref{ex4} in the case of RT: $\eta(y)$, relaxation factor and $u(T,x)$.}
    \label{fig:L41}
\end{figure}

\begin{figure}[]
  \centering
    % ��һ��������ͼ
    \begin{minipage}[b]{0.48\textwidth}
        \centering
        \includegraphics[width=0.85\linewidth]{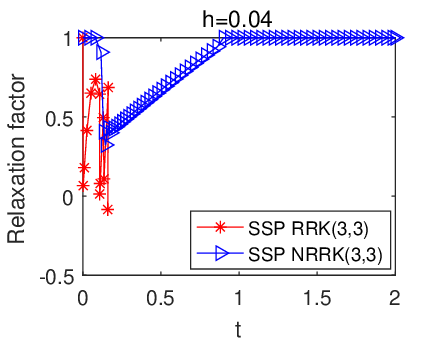}
    \end{minipage}
    \hfill
    \begin{minipage}[b]{0.48\textwidth}
        \centering
        \includegraphics[width=0.85\linewidth]{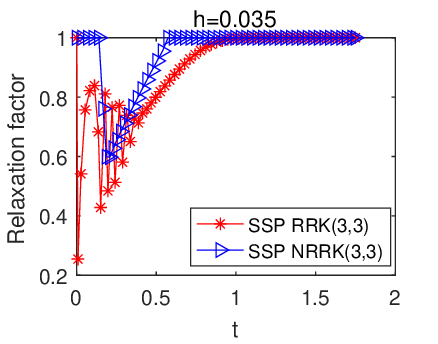}
    \end{minipage}

    \caption{~Comparison of the relaxation factor of two classes of relaxation methods in the case of RT for Example \ref{ex4}.}
    \label{fig:L42}
\end{figure}

In this example, we compare the performance of the two class of relaxation methods in the case where $\eta(y)$ does not take the simple $L^2$ norm.
Let $M=40, \alpha=0.005, T=50h$ and the coefficient $C_0 = \frac{1}{3h_x}$ in the Definition \ref{def1}, we can obtain Figures \ref{fig:L41} and \ref{fig:L42}.
Similarly, in this example, the applicable time step-size range of our method SSP NRRK(3,3) is still larger than that of method SSP RRK(3,3).

\begin{figure}[]
  \centering
    % ��һ��������ͼ
    \begin{minipage}[b]{0.32\textwidth}
        \centering
        \includegraphics[width=1.0\linewidth]{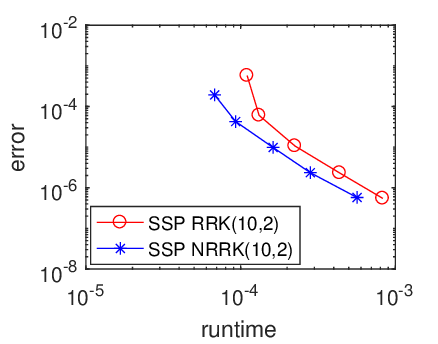}
    \end{minipage}
    \hfill
    \begin{minipage}[b]{0.32\textwidth}
        \centering
        \includegraphics[width=1.0\linewidth]{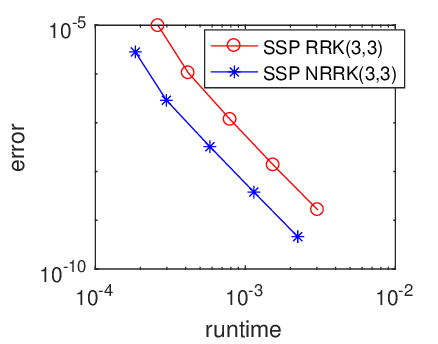}
    \end{minipage}
    \hfill
    \begin{minipage}[b]{0.32\textwidth}
        \centering
        \includegraphics[width=1.0\linewidth]{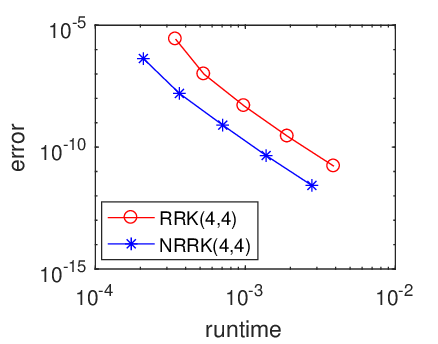}
    \end{minipage}

    \caption{~Comparison of the efficiency of two classes of relaxation methods in the case of RT for Example \ref{ex4}.}
    \label{fig:L43}
\end{figure}

Let $M=40,\alpha=0.005, T=1$, we can obtain Figure \ref{fig:L43}, which also shows that our NRRK methods are more efficient than the RRK methods.
In this example, the RRK methods require computing the derivative of $\eta(y)$ multiple times and solving a quadratic equation at each step,
whereas our NRRK methods do not require computing the derivative of $\eta(y)$ and need to solve a quadratic equation only at a subset of steps (when $h$ is relatively small, this number of steps is very small).
Therefore, our NRRK methods have a cost advantage.
In fact, it is easy to see from Figure \ref{fig:L43} that, at the same time step-size, the running time of our NRRK methods is less than that of the RRK methods.

\section{Conclusion}
\label{sec.5}

In this paper, we propose an innovative relaxation factor selection technique for the RRK methods.
We compare our new relaxation technique with the existing commonly used relaxation technique from both theoretical analysis and numerical tests.
The comparison results show that, in the dissipative case, our relaxation technique enables the corresponding RRK methods to exhibit advantages in robustness and computational efficiency.
In future work, we consider applying this new relaxation technique to other types of methods, such as implicit-explicit methods, exponential methods and explicit stabilized
Runge-Kutta-Chebyshev methods.

\section*{Data availability}
No data was used for the research described in the article.

\section*{Acknowledgments}
This research is supported by
the Natural Science Foundation of Hunan Province of China (No. 2023JJ40615) 
and the Excellent Youth Foundation of the Education Department of Hunan Province (No. 25B0151).

During the preparation of this manuscript, the AI model DeepSeek was used for English translation. The author takes full responsibility for the accuracy and integrity of the manuscript.

%%===========================================================================================%%
%% If you are submitting to one of the Nature Portfolio journals, using the eJP submission   %%
%% system, please include the references within the manuscript file itself. You may do this  %%
%% by copying the reference list from your .bbl file, paste it into the main manuscript .tex %%
%% file, and delete the associated \verb+\bibliography+ commands.                            %%
%%===========================================================================================%%

\bibliography{NRRK}% common bib file

%% BioMed_Central_Bib_Style_v1.01

\begin{thebibliography}{29}
% BibTex style file: bmc-mathphys.bst (version 2.1), 2014-07-24
\ifx \bisbn   \undefined \def \bisbn  #1{ISBN #1}\fi
\ifx \binits  \undefined \def \binits#1{#1}\fi
\ifx \bauthor  \undefined \def \bauthor#1{#1}\fi
\ifx \batitle  \undefined \def \batitle#1{#1}\fi
\ifx \bjtitle  \undefined \def \bjtitle#1{#1}\fi
\ifx \bvolume  \undefined \def \bvolume#1{\textbf{#1}}\fi
\ifx \byear  \undefined \def \byear#1{#1}\fi
\ifx \bissue  \undefined \def \bissue#1{#1}\fi
\ifx \bfpage  \undefined \def \bfpage#1{#1}\fi
\ifx \blpage  \undefined \def \blpage #1{#1}\fi
\ifx \burl  \undefined \def \burl#1{\textsf{#1}}\fi
\ifx \doiurl  \undefined \def \doiurl#1{\url{https://doi.org/#1}}\fi
\ifx \betal  \undefined \def \betal{\textit{et al.}}\fi
\ifx \binstitute  \undefined \def \binstitute#1{#1}\fi
\ifx \binstitutionaled  \undefined \def \binstitutionaled#1{#1}\fi
\ifx \bctitle  \undefined \def \bctitle#1{#1}\fi
\ifx \beditor  \undefined \def \beditor#1{#1}\fi
\ifx \bpublisher  \undefined \def \bpublisher#1{#1}\fi
\ifx \bbtitle  \undefined \def \bbtitle#1{#1}\fi
\ifx \bedition  \undefined \def \bedition#1{#1}\fi
\ifx \bseriesno  \undefined \def \bseriesno#1{#1}\fi
\ifx \blocation  \undefined \def \blocation#1{#1}\fi
\ifx \bsertitle  \undefined \def \bsertitle#1{#1}\fi
\ifx \bsnm \undefined \def \bsnm#1{#1}\fi
\ifx \bsuffix \undefined \def \bsuffix#1{#1}\fi
\ifx \bparticle \undefined \def \bparticle#1{#1}\fi
\ifx \barticle \undefined \def \barticle#1{#1}\fi
\bibcommenthead
\ifx \bconfdate \undefined \def \bconfdate #1{#1}\fi
\ifx \botherref \undefined \def \botherref #1{#1}\fi
\ifx \url \undefined \def \url#1{\textsf{#1}}\fi
\ifx \bchapter \undefined \def \bchapter#1{#1}\fi
\ifx \bbook \undefined \def \bbook#1{#1}\fi
\ifx \bcomment \undefined \def \bcomment#1{#1}\fi
\ifx \oauthor \undefined \def \oauthor#1{#1}\fi
\ifx \citeauthoryear \undefined \def \citeauthoryear#1{#1}\fi
\ifx \endbibitem  \undefined \def \endbibitem {}\fi
\ifx \bconflocation  \undefined \def \bconflocation#1{#1}\fi
\ifx \arxivurl  \undefined \def \arxivurl#1{\textsf{#1}}\fi
\csname PreBibitemsHook\endcsname

%%% 1
\bibitem[\protect\citeauthoryear{Sun and Shu}{2019}]{MR3953465}
\begin{barticle}
\bauthor{\bsnm{Sun}, \binits{Z.}},
\bauthor{\bsnm{Shu}, \binits{C.-W.}}:
\batitle{Strong stability of explicit {R}unge-{K}utta time discretizations}.
\bjtitle{SIAM Journal on Numerical Analysis}
\bvolume{57}(\bissue{3}),
\bfpage{1158}--\blpage{1182}
(\byear{2019})
\end{barticle}
\endbibitem

%%% 2
\bibitem[\protect\citeauthoryear{Sun and Shu}{2017}]{MR3690156}
\begin{barticle}
\bauthor{\bsnm{Sun}, \binits{Z.}},
\bauthor{\bsnm{Shu}, \binits{C.-W.}}:
\batitle{Stability of the fourth order {R}unge-{K}utta method for
  time-dependent partial differential equations}.
\bjtitle{Annals of Mathematical Sciences and Applications}
\bvolume{2}(\bissue{2}),
\bfpage{255}--\blpage{284}
(\byear{2017})
\end{barticle}
\endbibitem

%%% 3
\bibitem[\protect\citeauthoryear{Tadmor}{2003}]{MR2249160}
\begin{barticle}
\bauthor{\bsnm{Tadmor}, \binits{E.}}:
\batitle{Entropy stability theory for difference approximations of nonlinear
  conservation laws and related time-dependent problems}.
\bjtitle{Acta Numerica}
\bvolume{12},
\bfpage{451}--\blpage{512}
(\byear{2003})
\end{barticle}
\endbibitem

%%% 4
\bibitem[\protect\citeauthoryear{Hairer and Wanner}{2010}]{MR2657217}
\begin{bbook}
\bauthor{\bsnm{Hairer}, \binits{E.}},
\bauthor{\bsnm{Wanner}, \binits{G.}}:
\bbtitle{Solving Ordinary Differential Equations. {II}}.
\bpublisher{Springer},
\blocation{Berlin}
(\byear{2010})
\end{bbook}
\endbibitem

%%% 5
\bibitem[\protect\citeauthoryear{Hairer et~al.}{2006}]{MR2221614}
\begin{bbook}
\bauthor{\bsnm{Hairer}, \binits{E.}},
\bauthor{\bsnm{Lubich}, \binits{C.}},
\bauthor{\bsnm{Wanner}, \binits{G.}}:
\bbtitle{Geometric Numerical Integration, 2nd Edn}.
\bpublisher{Springer},
\blocation{Berlin}
(\byear{2006})
\end{bbook}
\endbibitem

%%% 6
\bibitem[\protect\citeauthoryear{Dekker and Verwer}{1984}]{MR774402}
\begin{bbook}
\bauthor{\bsnm{Dekker}, \binits{K.}},
\bauthor{\bsnm{Verwer}, \binits{J.G.}}:
\bbtitle{Stability of {R}unge-{K}utta Methods for Stiff Nonlinear Differential
  Equations}.
\bpublisher{North-Holland Publishing Co.},
\blocation{Amsterdam}
(\byear{1984})
\end{bbook}
\endbibitem

%%% 7
\bibitem[\protect\citeauthoryear{Del~Buono and
  Mastroserio}{2002}]{del2002explicit}
\begin{barticle}
\bauthor{\bsnm{Del~Buono}, \binits{N.}},
\bauthor{\bsnm{Mastroserio}, \binits{C.}}:
\batitle{Explicit methods based on a class of four stage fourth order
  {R}unge--{K}utta methods for preserving quadratic laws}.
\bjtitle{Journal of computational and applied mathematics}
\bvolume{140}(\bissue{1-2}),
\bfpage{231}--\blpage{243}
(\byear{2002})
\end{barticle}
\endbibitem

%%% 8
\bibitem[\protect\citeauthoryear{Calvo et~al.}{2006}]{calvo2006preservation}
\begin{barticle}
\bauthor{\bsnm{Calvo}, \binits{M.}},
\bauthor{\bsnm{Hern{\'a}ndez-Abreu}, \binits{D.}},
\bauthor{\bsnm{Montijano}, \binits{J.I.}},
\bauthor{\bsnm{R{\'a}ndez}, \binits{L.}}:
\batitle{On the preservation of invariants by explicit {R}unge--{K}utta
  methods}.
\bjtitle{SIAM Journal on Scientific Computing}
\bvolume{28}(\bissue{3}),
\bfpage{868}--\blpage{885}
(\byear{2006})
\end{barticle}
\endbibitem

%%% 9
\bibitem[\protect\citeauthoryear{Calvo et~al.}{2010}]{calvo2010projection}
\begin{barticle}
\bauthor{\bsnm{Calvo}, \binits{M.}},
\bauthor{\bsnm{Laburta}, \binits{M.}},
\bauthor{\bsnm{Montijano}, \binits{J.}},
\bauthor{\bsnm{R{\'a}ndez}, \binits{L.}}:
\batitle{Projection methods preserving {L}yapunov functions}.
\bjtitle{BIT Numerical Mathematics}
\bvolume{50}(\bissue{2}),
\bfpage{223}--\blpage{241}
(\byear{2010})
\end{barticle}
\endbibitem

%%% 10
\bibitem[\protect\citeauthoryear{Ketcheson}{2019}]{ketcheson2019relaxation}
\begin{barticle}
\bauthor{\bsnm{Ketcheson}, \binits{D.I.}}:
\batitle{Relaxation {R}unge--{K}utta methods: conservation and stability for
  inner-product norms}.
\bjtitle{SIAM Journal on Numerical Analysis}
\bvolume{57}(\bissue{6}),
\bfpage{2850}--\blpage{2870}
(\byear{2019})
\end{barticle}
\endbibitem

%%% 11
\bibitem[\protect\citeauthoryear{Ranocha and
  Ketcheson}{2020}]{ranocha2020relaxationH}
\begin{barticle}
\bauthor{\bsnm{Ranocha}, \binits{H.}},
\bauthor{\bsnm{Ketcheson}, \binits{D.I.}}:
\batitle{Relaxation {R}unge--{K}utta methods for {H}amiltonian problems}.
\bjtitle{Journal of Scientific Computing}
\bvolume{84}(\bissue{1}),
\bfpage{17}
(\byear{2020})
\end{barticle}
\endbibitem

%%% 12
\bibitem[\protect\citeauthoryear{Ranocha et~al.}{2020a}]{ranocha2020relaxation}
\begin{barticle}
\bauthor{\bsnm{Ranocha}, \binits{H.}},
\bauthor{\bsnm{Sayyari}, \binits{M.}},
\bauthor{\bsnm{Dalcin}, \binits{L.}},
\bauthor{\bsnm{Parsani}, \binits{M.}},
\bauthor{\bsnm{Ketcheson}, \binits{D.I.}}:
\batitle{Relaxation {R}unge--{K}utta methods: fully discrete explicit
  entropy-stable schemes for the compressible {E}uler and {N}avier--{S}tokes
  equations}.
\bjtitle{SIAM Journal on Scientific Computing}
\bvolume{42}(\bissue{2}),
\bfpage{612}--\blpage{638}
(\byear{2020})
\end{barticle}
\endbibitem

%%% 13
\bibitem[\protect\citeauthoryear{Ranocha et~al.}{2020b}]{ranocha2020general}
\begin{barticle}
\bauthor{\bsnm{Ranocha}, \binits{H.}},
\bauthor{\bsnm{L{\'o}czi}, \binits{L.}},
\bauthor{\bsnm{Ketcheson}, \binits{D.I.}}:
\batitle{General relaxation methods for initial-value problems with application
  to multistep schemes}.
\bjtitle{Numerische Mathematik}
\bvolume{146}(\bissue{4}),
\bfpage{875}--\blpage{906}
(\byear{2020})
\end{barticle}
\endbibitem

%%% 14
\bibitem[\protect\citeauthoryear{Li et~al.}{2023}]{li2023implicit}
\begin{barticle}
\bauthor{\bsnm{Li}, \binits{D.}},
\bauthor{\bsnm{Li}, \binits{X.}},
\bauthor{\bsnm{Zhang}, \binits{Z.}}:
\batitle{Implicit-explicit relaxation {R}unge-{K}utta methods: construction,
  analysis and applications to {PDE}s}.
\bjtitle{Mathematics of Computation}
\bvolume{92}(\bissue{339}),
\bfpage{117}--\blpage{146}
(\byear{2023})
\end{barticle}
\endbibitem

%%% 15
\bibitem[\protect\citeauthoryear{Li and Li}{2023}]{li2023relaxation}
\begin{barticle}
\bauthor{\bsnm{Li}, \binits{D.}},
\bauthor{\bsnm{Li}, \binits{X.}}:
\batitle{Relaxation exponential {R}osenbrock-type methods for oscillatory
  {H}amiltonian systems}.
\bjtitle{SIAM Journal on Scientific Computing}
\bvolume{45}(\bissue{6}),
\bfpage{2886}--\blpage{2911}
(\byear{2023})
\end{barticle}
\endbibitem

%%% 16
\bibitem[\protect\citeauthoryear{Li et~al.}{2023}]{MR4536171}
\begin{barticle}
\bauthor{\bsnm{Li}, \binits{D.}},
\bauthor{\bsnm{Li}, \binits{X.}},
\bauthor{\bsnm{Zhang}, \binits{Z.}}:
\batitle{Linearly implicit and high-order energy-preserving relaxation schemes
  for highly oscillatory {H}amiltonian systems}.
\bjtitle{Journal of Computational Physics}
\bvolume{477},
\bfpage{111925}
(\byear{2023})
\end{barticle}
\endbibitem

%%% 17
\bibitem[\protect\citeauthoryear{Zhang et~al.}{2026}]{zhang2026class}
\begin{barticle}
\bauthor{\bsnm{Zhang}, \binits{G.}},
\bauthor{\bsnm{Cui}, \binits{L.}},
\bauthor{\bsnm{Xiao}, \binits{A.}},
\bauthor{\bsnm{Tang}, \binits{X.}}:
\batitle{A class of relaxed implicit-explicit {R}unge-{K}utta-{R}osenbrock
  methods with structure-preservation}.
\bjtitle{Communications in Computational Physics}
\bvolume{40}(\bissue{5}),
\bfpage{1537}--\blpage{1566}
(\byear{2026})
\end{barticle}
\endbibitem

%%% 18
\bibitem[\protect\citeauthoryear{Li et~al.}{2025}]{li2025stabilized}
\begin{barticle}
\bauthor{\bsnm{Li}, \binits{D.}},
\bauthor{\bsnm{Li}, \binits{X.}},
\bauthor{\bsnm{Zhang}, \binits{J.}},
\bauthor{\bsnm{Zhang}, \binits{Z.}}:
\batitle{Stabilized multiple-relaxation implicit-explicit {R}unge-{K}utta
  methods for nonlinear {G}ross-{P}itaevskii equations}.
\bjtitle{Journal of Computational Physics}
\bvolume{538},
\bfpage{114183}
(\byear{2025})
\end{barticle}
\endbibitem

%%% 19
\bibitem[\protect\citeauthoryear{Li and Li}{2024}]{li2024multiple}
\begin{barticle}
\bauthor{\bsnm{Li}, \binits{D.}},
\bauthor{\bsnm{Li}, \binits{X.}}:
\batitle{Multiple relaxation exponential {R}unge--{K}utta methods for the
  nonlinear {S}chr{\"o}dinger equation}.
\bjtitle{SIAM Journal on Numerical Analysis}
\bvolume{62}(\bissue{6}),
\bfpage{2719}--\blpage{2744}
(\byear{2024})
\end{barticle}
\endbibitem

%%% 20
\bibitem[\protect\citeauthoryear{Biswas and Ketcheson}{2023}]{MR4627379}
\begin{barticle}
\bauthor{\bsnm{Biswas}, \binits{A.}},
\bauthor{\bsnm{Ketcheson}, \binits{D.I.}}:
\batitle{Multiple-relaxation {R}unge {K}utta methods for conservative dynamical
  systems}.
\bjtitle{Journal of Scientific Computing}
\bvolume{97}(\bissue{1}),
\bfpage{4}
(\byear{2023})
\end{barticle}
\endbibitem

%%% 21
\bibitem[\protect\citeauthoryear{Biswas and Ketcheson}{2024}]{MR4839169}
\begin{barticle}
\bauthor{\bsnm{Biswas}, \binits{A.}},
\bauthor{\bsnm{Ketcheson}, \binits{D.I.}}:
\batitle{Accurate solution of the nonlinear {S}chr\"odinger equation via
  conservative multiple-relaxation {I}m{E}x methods}.
\bjtitle{SIAM Journal on Scientific Computing}
\bvolume{46}(\bissue{6}),
\bfpage{3827}--\blpage{3848}
(\byear{2024})
\end{barticle}
\endbibitem

%%% 22
\bibitem[\protect\citeauthoryear{Bleecke and Ranocha}{2026}]{MR4997797}
\begin{barticle}
\bauthor{\bsnm{Bleecke}, \binits{S.}},
\bauthor{\bsnm{Ranocha}, \binits{H.}}:
\batitle{Relaxation {R}unge-{K}utta methods with first-same-as-last structure}.
\bjtitle{Journal of Scientific Computing}
\bvolume{106}(\bissue{1}),
\bfpage{18}
(\byear{2026})
\end{barticle}
\endbibitem

%%% 23
\bibitem[\protect\citeauthoryear{Al~Jahdali et~al.}{2022}]{MR4432266}
\begin{barticle}
\bauthor{\bsnm{Al~Jahdali}, \binits{R.}},
\bauthor{\bsnm{Dalcin}, \binits{L.}},
\bauthor{\bsnm{Parsani}, \binits{M.}}:
\batitle{On the performance of relaxation and adaptive explicit {R}unge-{K}utta
  schemes for high-order compressible flow simulations}.
\bjtitle{Journal of Computational Physics}
\bvolume{464},
\bfpage{111333}
(\byear{2022})
\end{barticle}
\endbibitem

%%% 24
\bibitem[\protect\citeauthoryear{van Der~Houwen and
  Sommeijer}{1980}]{van1980internal}
\begin{barticle}
\bauthor{\bsnm{Der~Houwen}, \binits{P.J.}},
\bauthor{\bsnm{Sommeijer}, \binits{B.P.}}:
\batitle{On the internal stability of explicit, m-stage {R}unge--{K}utta
  methods for large m-values}.
\bjtitle{ZAMM-Journal of Applied Mathematics and Mechanics/Zeitschrift f{\"u}r
  Angewandte Mathematik und Mechanik}
\bvolume{60}(\bissue{10}),
\bfpage{479}--\blpage{485}
(\byear{1980})
\end{barticle}
\endbibitem

%%% 25
\bibitem[\protect\citeauthoryear{Verwer et~al.}{1990}]{verwer1990convergence}
\begin{barticle}
\bauthor{\bsnm{Verwer}, \binits{J.G.}},
\bauthor{\bsnm{Hundsdorfer}, \binits{W.H.}},
\bauthor{\bsnm{Sommeijer}, \binits{B.P.}}:
\batitle{Convergence properties of the {R}unge--{K}utta-{C}hebyshev method}.
\bjtitle{Numerische Mathematik}
\bvolume{57}(\bissue{1}),
\bfpage{157}--\blpage{178}
(\byear{1990})
\end{barticle}
\endbibitem

%%% 26
\bibitem[\protect\citeauthoryear{Tang and Xiao}{2020}]{tang2020improved}
\begin{barticle}
\bauthor{\bsnm{Tang}, \binits{X.}},
\bauthor{\bsnm{Xiao}, \binits{A.}}:
\batitle{Improved {R}unge--{K}utta--{C}hebyshev methods}.
\bjtitle{Mathematics and Computers in Simulation}
\bvolume{174},
\bfpage{59}--\blpage{75}
(\byear{2020})
\end{barticle}
\endbibitem

%%% 27
\bibitem[\protect\citeauthoryear{Spiteri and Ruuth}{2002}]{MR1921666}
\begin{barticle}
\bauthor{\bsnm{Spiteri}, \binits{R.J.}},
\bauthor{\bsnm{Ruuth}, \binits{S.J.}}:
\batitle{A new class of optimal high-order strong-stability-preserving time
  discretization methods}.
\bjtitle{SIAM Journal on Numerical Analysis}
\bvolume{40}(\bissue{2}),
\bfpage{469}--\blpage{491}
(\byear{2002})
\end{barticle}
\endbibitem

%%% 28
\bibitem[\protect\citeauthoryear{Gottlieb}{1998}]{gottliebs1998total}
\begin{barticle}
\bauthor{\bsnm{Gottlieb}, \binits{S.C.-W.} \bsuffix{Sigal}}:
\batitle{Total variation diminishing {R}unge--{K}utta schemes}.
\bjtitle{Mathematics of Computation}
\bvolume{67}(\bissue{221}),
\bfpage{73}--\blpage{85}
(\byear{1998})
\end{barticle}
\endbibitem

%%% 29
\bibitem[\protect\citeauthoryear{Gottlieb et~al.}{2001}]{gottlieb2001strong}
\begin{barticle}
\bauthor{\bsnm{Gottlieb}, \binits{S.}},
\bauthor{\bsnm{Shu}, \binits{C.-W.}},
\bauthor{\bsnm{Tadmor}, \binits{E.}}:
\batitle{Strong stability-preserving high-order time discretization methods}.
\bjtitle{SIAM review}
\bvolume{43}(\bissue{1}),
\bfpage{89}--\blpage{112}
(\byear{2001})
\end{barticle}
\endbibitem

\end{thebibliography}
%% if required, the content of .bbl file can be included here once bbl is generated
%%\input sn-article.bbl

\end{document}